\documentclass[11pt]{amsart}
\usepackage{graphicx} 
\usepackage{amsmath, amssymb, amsthm}
\usepackage{adjustbox}

\usepackage[backref=page]{hyperref}

\usepackage{extarrows}

\usepackage{amsmath}
\usepackage{amsfonts}
\usepackage{amssymb}
\usepackage{amscd}
\usepackage{color}
\usepackage{xcolor}
\usepackage{hyperref}
\usepackage{mathrsfs}
\usepackage{eucal}
\usepackage{upgreek}
\usepackage[makeroom]{cancel}
\usepackage[normalem]{ulem}
\usepackage{array}
\usepackage{verbatim}
\usepackage{mathtools}
\usepackage{stmaryrd}

\usepackage[inline]{enumitem}

\usepackage{xy}
\xyoption{all}
\usepackage{tikz-cd}

\newcommand{\nc}{\newcommand}

\nc{\md}{\operatorname{-}}

\nc{\CC}{{\mathbb{C}}}
\nc{\DD}{{\mathbb{D}}}
\nc{\LL}{{\mathbb{L}}}
\nc{\FF}{{\mathbb{F}}}
\nc{\RR}{{\mathbb{R}}}
\renewcommand{\P}{{\mathbb{P}}}
\nc{\OO}{{\mathbb{O}}}

\nc{\QQ}{{\mathbb{Q}}}
\nc{\ZZ}{{\mathbb{Z}}}
\nc{\Zp}{{\mathbb{Z}_{(p)}}}
\nc{\Fp}{{\mathbb{F}_{p}}}
\nc{\Z}{{\mathbb{Z}}}

\nc{\cA}{{\mathcal{A}}}
\nc{\cB}{{\mathcal{B}}}
\nc{\cBstd}{{\cB^{\rm std}}}
\nc{\cC}{{\mathcal{C}}}
\nc{\cD}{{\mathcal{D}}}
\nc{\cE}{{\mathcal{E}}}
\nc{\cF}{{\mathcal{F}}}
\nc{\cG}{{\mathcal{G}}}
\nc{\cH}{{\mathcal{H}}}
\nc{\cI}{{\mathcal{I}}}
\nc{\cJ}{{\mathcal{J}}}
\nc{\cK}{{\mathcal{K}}}
\nc{\cKstd}{{\cK^{\rm std}}}
\nc{\cL}{{\mathcal{L}}}
\nc{\cM}{{\mathcal{M}}}
\nc{\cN}{{\mathcal{N}}}
\nc{\cO}{{\mathcal{O}}}
\nc{\cP}{{\mathcal{P}}}
\nc{\cQ}{{\mathcal{Q}}}
\nc{\cR}{{\mathcal{R}}}
\nc{\cS}{{\mathcal{S}}}
\nc{\cT}{{\mathcal{T}}}
\nc{\cU}{{\mathcal{U}}}
\nc{\cV}{{\mathcal{V}}}
\nc{\cW}{{\mathcal{W}}}
\nc{\cX}{{\mathcal{X}}}
\nc{\cY}{{\mathcal{Y}}}
\nc{\cZ}{{\mathcal{Z}}}

\nc{\rc}{{\mathrm{c}}}
\nc{\rd}{{\mathrm{d}}}
\nc{\rf}{{\mathrm{f}}}
\nc{\rh}{{\mathrm{h}}}
\nc{\rrm}{{\mathrm{m}}}
\nc{\rs}{{\mathrm{s}}}
\nc{\rch}{{\mathrm{ch}}}
\nc{\rtd}{{\mathrm{td}}}

\nc{\rA}{{\mathrm{A}}}
\nc{\rB}{{\mathrm{B}}}
\nc{\rC}{{\mathrm{C}}}
\nc{\rD}{{\mathrm{D}}}
\nc{\rE}{{\mathrm{E}}}
\nc{\rF}{{\mathrm{F}}}
\nc{\rG}{{\mathrm{G}}}
\nc{\rH}{{\mathrm{H}}}
\nc{\rI}{{\mathrm{I}}}
\nc{\rJ}{{\mathrm{J}}}
\nc{\rK}{{\mathrm{K}}}
\nc{\rL}{{\mathrm{L}}}
\nc{\rM}{{\mathrm{M}}}
\nc{\rN}{{\mathrm{N}}}
\nc{\rO}{{\mathrm{O}}}
\nc{\rP}{{\mathrm{P}}}
\nc{\rQ}{{\mathrm{Q}}}
\nc{\rR}{{\mathrm{R}}}
\nc{\rS}{{\mathrm{S}}}
\nc{\rT}{{\mathrm{T}}}
\nc{\rU}{{\mathrm{U}}}
\nc{\rV}{{\mathrm{V}}}
\nc{\rW}{{\mathrm{W}}}
\nc{\rX}{{\mathrm{X}}}
\nc{\rY}{{\mathrm{Y}}}
\nc{\rZ}{{\mathrm{Z}}}

\nc{\bA}{{\mathbf{A}}}
\nc{\bB}{{\mathbf{B}}}
\nc{\bC}{{\mathbf{C}}}
\nc{\bD}{{\mathbf{D}}}
\nc{\bE}{{\mathbf{E}}}
\nc{\bF}{{\mathbf{F}}}
\nc{\bG}{{\mathbf{G}}}
\nc{\bH}{{\mathbf{H}}}
\nc{\bI}{{\mathbf{I}}}
\nc{\bJ}{{\mathbf{J}}}
\nc{\bK}{{\mathbf{K}}}
\nc{\bL}{{\mathbf{L}}}
\nc{\bM}{{\mathbf{M}}}
\nc{\bN}{{\mathbf{N}}}
\nc{\bO}{{\mathbf{O}}}
\nc{\bP}{{\mathbf{P}}}
\nc{\bQ}{{\mathbf{Q}}}
\nc{\bR}{{\mathbf{R}}}
\nc{\bS}{{\mathbf{S}}}
\nc{\bT}{{\mathbf{T}}}
\nc{\bU}{{\mathbf{U}}}
\nc{\bV}{{\mathbf{V}}}
\nc{\bW}{{\mathbf{W}}}
\nc{\bX}{{\mathbf{X}}}
\nc{\bY}{{\mathbf{Y}}}
\nc{\bZ}{{\mathbf{Z}}}

\nc{\ba}{{\mathbf{a}}}
\nc{\bb}{{\mathbf{b}}}
\nc{\bc}{{\mathbf{c}}}
\nc{\bd}{{\mathbf{d}}}
\nc{\be}{{\mathbf{e}}}
\nc{\bg}{{\mathbf{g}}}
\nc{\bh}{{\mathbf{h}}}
\nc{\bi}{{\mathbf{i}}}
\nc{\bj}{{\mathbf{j}}}
\nc{\bk}{{\mathbf{k}}}
\nc{\bl}{{\mathbf{l}}}
\nc{\bm}{{\mathbf{m}}}
\nc{\bn}{{\mathbf{n}}}
\nc{\bo}{{\mathbf{o}}}
\nc{\bp}{{\mathbf{p}}}
\nc{\bq}{{\mathbf{q}}}
\nc{\br}{{\mathbf{r}}}
\nc{\bs}{{\mathbf{s}}}
\nc{\bt}{{\mathbf{t}}}
\nc{\bu}{{\mathbf{u}}}
\nc{\bv}{{\mathbf{v}}}
\nc{\bw}{{\mathbf{w}}}
\nc{\bx}{{\mathbf{x}}}
\nc{\by}{{\mathbf{y}}}
\nc{\bz}{{\mathbf{z}}}

\nc{\fA}{{\mathfrak{A}}}
\nc{\fB}{{\mathfrak{B}}}
\nc{\fC}{{\mathfrak{C}}}
\nc{\fD}{{\mathfrak{D}}}
\nc{\fE}{{\mathfrak{E}}}
\nc{\fF}{{\mathfrak{F}}}
\nc{\fG}{{\mathfrak{G}}}
\nc{\fH}{{\mathfrak{H}}}
\nc{\fI}{{\mathfrak{I}}}
\nc{\fJ}{{\mathfrak{J}}}
\nc{\fK}{{\mathfrak{K}}}
\nc{\fL}{{\mathfrak{L}}}
\nc{\fM}{{\mathfrak{M}}}
\nc{\fN}{{\mathfrak{N}}}
\nc{\fO}{{\mathfrak{O}}}
\nc{\fP}{{\mathfrak{P}}}
\nc{\fQ}{{\mathfrak{Q}}}
\nc{\fR}{{\mathfrak{R}}}
\nc{\fS}{{\mathfrak{S}}}
\nc{\fT}{{\mathfrak{T}}}
\nc{\fU}{{\mathfrak{U}}}
\nc{\fV}{{\mathfrak{V}}}
\nc{\fW}{{\mathfrak{W}}}
\nc{\fX}{{\mathfrak{X}}}
\nc{\fY}{{\mathfrak{Y}}}
\nc{\fZ}{{\mathfrak{Z}}}

\nc{\fa}{{\mathfrak{a}}}
\nc{\fb}{{\mathfrak{b}}}
\nc{\fc}{{\mathfrak{c}}}
\nc{\fd}{{\mathfrak{d}}}
\nc{\fe}{{\mathfrak{e}}}
\nc{\ff}{{\mathfrak{f}}}
\nc{\fg}{{\mathfrak{g}}}
\nc{\fh}{{\mathfrak{h}}}
\nc{\fj}{{\mathfrak{j}}}
\nc{\fk}{{\mathfrak{k}}}
\nc{\fl}{{\mathfrak{l}}}
\nc{\fm}{{\mathfrak{m}}}
\nc{\fn}{{\mathfrak{n}}}
\nc{\fo}{{\mathfrak{o}}}
\nc{\fp}{{\mathfrak{p}}}
\nc{\fq}{{\mathfrak{q}}}
\nc{\fr}{{\mathfrak{r}}}
\nc{\fs}{{\mathfrak{s}}}
\nc{\ft}{{\mathfrak{t}}}
\nc{\fu}{{\mathfrak{u}}}
\nc{\fv}{{\mathfrak{v}}}
\nc{\fw}{{\mathfrak{w}}}
\nc{\fx}{{\mathfrak{x}}}
\nc{\fy}{{\mathfrak{y}}}
\nc{\fz}{{\mathfrak{z}}}

\nc{\sA}{{\mathsf{A}}}
\nc{\sB}{{\mathsf{B}}}
\nc{\sC}{{\mathsf{C}}}
\nc{\sD}{{\mathsf{D}}}
\nc{\sE}{{\mathsf{E}}}
\nc{\sF}{{\mathsf{F}}}
\nc{\sG}{{\mathsf{G}}}
\nc{\sH}{{\mathsf{H}}}
\nc{\sI}{{\mathsf{I}}}
\nc{\sJ}{{\mathsf{J}}}
\nc{\sK}{{\mathsf{K}}}
\nc{\sL}{{\mathsf{L}}}
\nc{\sM}{{\mathsf{M}}}
\nc{\sN}{{\mathsf{N}}}
\nc{\sO}{{\mathsf{O}}}
\nc{\sP}{{\mathsf{P}}}
\nc{\sQ}{{\mathsf{Q}}}
\nc{\sR}{{\mathsf{R}}}
\nc{\sS}{{\mathsf{S}}}
\nc{\sT}{{\mathsf{T}}}
\nc{\sU}{{\mathsf{U}}}
\nc{\sV}{{\mathsf{V}}}
\nc{\sW}{{\mathsf{W}}}
\nc{\sX}{{\mathsf{X}}}
\nc{\sY}{{\mathsf{Y}}}
\nc{\sZ}{{\mathsf{Z}}}

\nc{\sa}{{\mathsf{a}}}
\nc{\sd}{{\mathsf{d}}}
\nc{\se}{{\mathsf{e}}}
\nc{\sg}{{\mathsf{g}}}
\nc{\sh}{{\mathsf{h}}}
\nc{\si}{{\mathsf{i}}}
\nc{\sj}{{\mathsf{j}}}
\nc{\sk}{{\mathsf{k}}}
\nc{\sm}{{\mathsf{m}}}
\nc{\sn}{{\mathsf{n}}}
\nc{\so}{{\mathsf{o}}}
\nc{\sq}{{\mathsf{q}}}
\nc{\sr}{{\mathsf{r}}}
\nc{\st}{{\mathsf{t}}}
\nc{\su}{{\mathsf{u}}}
\nc{\sv}{{\mathsf{v}}}
\nc{\sw}{{\mathsf{w}}}
\nc{\sx}{{\mathsf{x}}}
\nc{\sy}{{\mathsf{y}}}
\nc{\sz}{{\mathsf{z}}}

\nc{\oA}{{\overline{A}}}
\nc{\oB}{{\overline{B}}}
\nc{\oC}{{\overline{C}}}
\nc{\oD}{{\overline{D}}}
\nc{\oE}{{\overline{E}}}
\nc{\oF}{{\overline{F}}}
\nc{\oG}{{\overline{G}}}
\nc{\oH}{{\overline{H}}}
\nc{\oI}{{\overline{I}}}
\nc{\oJ}{{\overline{J}}}
\nc{\oK}{{\overline{K}}}
\nc{\oL}{{\overline{L}}}
\nc{\oM}{{\overline{M}}}
\nc{\oN}{{\overline{N}}}
\nc{\oO}{{\overline{O}}}
\nc{\oP}{{\overline{P}}}
\nc{\oQ}{{\overline{Q}}}
\nc{\oR}{{\overline{R}}}
\nc{\oS}{{\overline{S}}}
\nc{\oT}{{\overline{T}}}
\nc{\oU}{{\overline{U}}}
\nc{\oV}{{\overline{V}}}
\nc{\oW}{{\overline{W}}}
\nc{\oX}{{\overline{X}}}
\nc{\oY}{{\overline{Y}}}
\nc{\oZ}{{\overline{Z}}}

\nc{\oa}{{\overline{a}}}
\nc{\ob}{{\overline{b}}}
\nc{\oc}{{\overline{c}}}
\nc{\od}{{\overline{d}}}
\nc{\of}{{\overline{f}}}
\nc{\og}{{\overline{g}}}
\nc{\oh}{{\overline{h}}}
\nc{\oi}{{\overline{i}}}
\nc{\oj}{{\overline{j}}}
\nc{\ok}{{\overline{k}}}
\nc{\ol}{{\overline{l}}}
\nc{\om}{{\overline{m}}}
\nc{\on}{{\overline{n}}}
\nc{\oo}{{\overline{o}}}
\nc{\op}{{\overline{p}}}
\nc{\oq}{{\overline{q}}}
\nc{\os}{{\overline{s}}}
\nc{\ot}{{\overline{t}}}
\nc{\ou}{{\overline{u}}}
\nc{\ov}{{\overline{v}}}
\nc{\ow}{{\overline{w}}}
\nc{\ox}{{\overline{x}}}
\nc{\oy}{{\overline{y}}}
\nc{\oz}{{\overline{z}}}

\nc{\tA}{{\tilde{A}}}
\nc{\tB}{{\tilde{B}}}
\nc{\tC}{{\tilde{C}}}
\nc{\tD}{{\tilde{D}}}
\nc{\tE}{{\tilde{E}}}
\nc{\tF}{{\tilde{F}}}
\nc{\tG}{{\tilde{G}}}
\nc{\tH}{{\tilde{H}}}
\nc{\tI}{{\tilde{I}}}
\nc{\tJ}{{\tilde{J}}}
\nc{\tK}{{\tilde{K}}}
\nc{\tL}{{\tilde{L}}}
\nc{\tM}{{\tilde{M}}}
\nc{\tN}{{\tilde{N}}}
\nc{\tO}{{\tilde{O}}}
\nc{\tP}{{\tilde{P}}}
\nc{\tQ}{{\tilde{Q}}}
\nc{\tR}{{\tilde{R}}}
\nc{\tS}{{\tilde{S}}}
\nc{\tT}{{\tilde{T}}}
\nc{\tU}{{\tilde{U}}}
\nc{\tV}{{\tilde{V}}}
\nc{\tW}{{\tilde{W}}}
\nc{\tX}{{\tilde{X}}}
\nc{\tY}{{\tilde{Y}}}
\nc{\tZ}{{\tilde{Z}}}

\nc{\tfD}{{\tilde{\fD}}}
\nc{\tcA}{{\tilde{\cA}}}
\nc{\tcB}{{\tilde{\cB}}}
\nc{\tcC}{{\tilde{\cC}}}
\nc{\tcD}{{\tilde{\cD}}}
\nc{\tcE}{{\tilde{\cE}}}
\nc{\tcF}{{\tilde{\cF}}}
\nc{\tcM}{{\tilde{\cM}}}
\nc{\tcP}{{\tilde{\cP}}}
\nc{\tcT}{{\tilde{\cT}}}

\nc{\ta}{{\tilde{a}}}
\nc{\tb}{{\tilde{b}}}
\nc{\tc}{{\tilde{c}}}
\nc{\td}{{\tilde{d}}}
\nc{\te}{{\tilde{e}}}
\nc{\tf}{{\tilde{f}}}
\nc{\tg}{{\tilde{g}}}
\nc{\ti}{{\tilde{\imath}}}
\nc{\tj}{{\tilde{j}}}
\nc{\tk}{{\tilde{k}}}
\nc{\tl}{{\tilde{l}}}
\nc{\tm}{{\tilde{m}}}
\nc{\tn}{{\tilde{n}}}
\nc{\tp}{{\tilde{p}}}
\nc{\tq}{{\tilde{q}}}
\nc{\tr}{{\tilde{r}}}
\nc{\ts}{{\tilde{s}}}
\nc{\tu}{{\tilde{u}}}
\nc{\tv}{{\tilde{v}}}
\nc{\tw}{{\tilde{w}}}
\nc{\tx}{{\tilde{x}}}
\nc{\ty}{{\tilde{y}}}
\nc{\tz}{{\tilde{z}}}

\nc{\hA}{{\hat{A}}}
\nc{\hB}{{\hat{B}}}
\nc{\hC}{{\hat{C}}}
\nc{\hD}{{\hat{D}}}
\nc{\hE}{{\hat{E}}}
\nc{\hF}{{\hat{F}}}
\nc{\hG}{{\hat{G}}}
\nc{\hH}{{\hat{H}}}
\nc{\hI}{{\hat{I}}}
\nc{\hJ}{{\hat{J}}}
\nc{\hK}{{\hat{K}}}
\nc{\hL}{{\hat{L}}}
\nc{\hM}{{\hat{M}}}
\nc{\hN}{{\hat{N}}}
\nc{\hO}{{\hat{O}}}
\nc{\hP}{{\hat{P}}}
\nc{\hQ}{{\hat{Q}}}
\nc{\hR}{{\hat{R}}}
\nc{\hS}{{\hat{S}}}
\nc{\hT}{{\hat{T}}}
\nc{\hU}{{\hat{U}}}
\nc{\hV}{{\hat{V}}}
\nc{\hW}{{\hat{W}}}
\nc{\hX}{{\widehat{X}}}
\nc{\hY}{{\hat{Y}}}
\nc{\hZ}{{\hat{Z}}}

\nc{\ha}{{\hat{a}}}
\nc{\hb}{{\hat{b}}}
\nc{\hc}{{\hat{c}}}
\nc{\hd}{{\hat{d}}}
\nc{\he}{{\hat{e}}}
\nc{\hg}{{\hat{g}}}
\nc{\hh}{{\hat{h}}}
\nc{\hi}{{\hat{i}}}
\nc{\hj}{{\hat{j}}}
\nc{\hk}{{\hat{k}}}
\nc{\hl}{{\hat{l}}}
\nc{\hm}{{\hat{m}}}
\nc{\hn}{{\hat{n}}}
\nc{\ho}{{\hat{o}}}
\nc{\hp}{{\hat{p}}}
\nc{\hq}{{\hat{q}}}
\nc{\hr}{{\hat{r}}}
\nc{\hs}{{\hat{s}}}
\nc{\hu}{{\hat{u}}}
\nc{\hv}{{\hat{v}}}
\nc{\hw}{{\hat{w}}}
\nc{\hx}{{\hat{x}}}
\nc{\hy}{{\hat{y}}}
\nc{\hz}{{\hat{z}}}

\nc{\hcC}{{\widehat{\cC}}}
\nc{\hcT}{{\widehat{\cT}}}

\nc{\eps}{\upepsilon}
\nc{\lan}{\big\langle}
\nc{\ran}{\big\rangle}
\nc{\kk}{{\Bbbk}}
\nc{\io}{\upiota}
\nc{\Kr}{\mathsf{Kr}}
\nc{\cKr}{\mathcal{K}\!\mathit{r}}

\nc{\Dm}{\bD^{-}}
\nc{\Db}{\bD^{\mathrm{b}}}
\nc{\Dbc}{\bD^{\mathrm{b}}_{\mathrm{c}}}
\nc{\Dp}{\bD^{\mathrm{perf}}}
\nc{\Dperf}{\bD^{\mathrm{perf}}}
\nc{\Dqc}{\bD_{\mathrm{qc}}}
\nc{\Du}{\bD}
\nc{\Dsing}{\bD^{\mathrm{sg}}}
\nc{\Dg}{\bD^{\mathrm{sg}}}

\def\ol{\overline}

\newcommand{\opp}{\mathrm{op}}

\nc{\Rn}{\rR_{\mathrm{node}}}
\nc{\Cn}{\cC_{\mathrm{node}}}
\nc{\Dfd}[1]{\bD_{\mathrm{fd}}(#1)}

\def\bw#1#2{\textstyle{\bigwedge\hskip-0.9mm^{#1}}\hskip0.2mm{#2}}

\nc{\xrightiso}[1]{ \xrightarrow[{\ \raisebox{0.5ex}[0ex][0ex]{$\sim$}\ }]{#1} }

\nc{\thick}{\mathbf{thick}}

\DeclareMathOperator{\isom}{\xto{\sim}}
\newcommand{\xisom}[1]{\overset{#1}{\isom}}
\DeclareMathOperator{\AV}{\mathrm{AV}}

\DeclareMathOperator{\Field}{\mathrm{Field}}

\DeclareMathOperator{\Set}{\mathrm{Set}}

\DeclareMathOperator{\Hom}{\mathrm{Hom}}

\DeclareMathOperator{\Fun}{\mathrm{Fun}}

\DeclareMathOperator{\End}{\mathrm{End}}

\DeclareMathOperator{\Spec}{\mathrm{Spec}}

\DeclareMathOperator{\Bl}{\mathrm{Bl}}

\DeclareMathOperator{\NS}{\mathrm{NS}}
\DeclareMathOperator{\Pic}{\mathrm{Pic}}

\newcommand{\Picf}[1][]{\underline{\mathrm{Pic}}^{#1}}

\DeclareMathOperator{\Br}{\mathrm{Br}}
\DeclareMathOperator{\Am}{\mathrm{Am}}
\DeclareMathOperator{\SB}{\mathrm{SB}}

\DeclareMathOperator{\CH}{\mathrm{CH}}

\DeclareMathOperator{\Ker}{\mathrm{Ker}}
\DeclareMathOperator{\Coker}{\mathrm{Coker}}
\DeclareMathOperator{\Ima}{\mathrm{Im}}

\usepackage{dsfont}
\newcommand{\un}{\ensuremath{\mathds{1}}} 

\ExplSyntaxOn
\NewDocumentCommand{\CM}{>{\SplitArgument{2}{,}} o}
  {
    \IfNoValueTF{#1}
      {\cM}
      {\CMaux#1}
  }
\NewDocumentCommand{\CMaux}{m m m}
  {
    \cM
    \IfNoValueF{#3}{#3}
    (
      #1
      \IfNoValueF{#2}
        {\tl_if_blank:nF {#2} {,\,#2}}
    )
  }
\ExplSyntaxOff

\NewDocumentCommand{\CMeff}{>{\SplitArgument{1}{,}} o}{%
  \IfNoValueTF{#1}
    {\cM^{\eff}}
    {\CMaux#1{^{\eff}}}%
}

\NewDocumentCommand{\CMnum}{>{\SplitArgument{1}{,}} o}{%
  \IfNoValueTF{#1}
    {\cM_{\num}}
    {\CMaux#1{_{\num}}}%
}

\NewDocumentCommand{\CMsp}{>{\SplitArgument{1}{,}} o}{%
  \IfNoValueTF{#1}
    {\cM_{\sp}}
    {\CMaux#1{_{\sp}}}%
}

\NewDocumentCommand{\CMsm}{>{\SplitArgument{1}{,}} o}{%
  \IfNoValueTF{#1}
    {\cM^{sm}}
    {\CMaux#1{^{sm}}}%
}

\DeclareMathOperator{\Ind}{\mathrm{Ind}}

\DeclareMathOperator{\ind}{\mathrm{ind}}

\DeclareMathOperator{\pr}{\mathrm{pr}}

\DeclareMathOperator{\id}{\mathrm{id}}

\DeclareMathOperator{\rank}{\mathrm{rk}}

\DeclareMathOperator{\ch}{\mathrm{ch}}

\DeclareMathOperator{\Gal}{\mathrm{Gal}}

\DeclareMathOperator{\M}{\mathrm{M}}

\def\wt{\widetilde}

\theoremstyle{plain}

\newtheorem{theorem}{Theorem}[section]
\newtheorem{conjecture}[theorem]{Conjecture}

\newtheorem{lemma}[theorem]{Lemma}
\newtheorem{proposition}[theorem]{Proposition}
\newtheorem{corollary}[theorem]{Corollary}

\newtheorem*{theorem*}{Theorem}

\theoremstyle{definition}

\newtheorem{definition}[theorem]{Definition}

\newtheorem{example}[theorem]{Example}

\theoremstyle{remark}

\newtheorem{remark}[theorem]{Remark}

\newenvironment{renumerate}{\begin{enumerate}[label={\textup{(\roman*)}}]}{\end{enumerate}}

\numberwithin{equation}{section} 

\newcommand{\dto}
{\dashrightarrow}
\newcommand{\xdto}[1]{\overset{#1}{\dashrightarrow}}

\newcommand{\ssec}{\subsection}

\newcommand{\ul}{\underline}
\newcommand{\vast}{\bBigg@{4}}
\newcommand{\Vast}{\bBigg@{5}}

\newcommand{\ga}{\alpha}
\newcommand{\gb}{\beta}
\newcommand{\gd}{\delta}

\newcommand{\gl}{\lambda}

\newcommand{\num}{\mathrm{num}}

\newcommand{\proj}[1]{\mathrm{proj}\text{--}{#1}}

\newcommand{\sep}{\mathrm{sep}}

\newcommand{\cnec}{\mathrel{:=}}
\newcommand*\eto{%
	\xrightarrow[]{\raisebox{-0.25 em}{\smash{\ensuremath{\sim}}}}%
}
\newcommand{\hto}{\hookrightarrow}

\newcommand{\xto}[1]{\xrightarrow{ #1 }}

\def\et{\text{\'et}}
\def\chr{\mathrm{char}}
\def\Var{\mathrm{Var}}

\newcommand{\pair}[4]{
    \begin{tikzcd}[ampersand replacement=\&]
        #1  \arrow[r, shift left, "#3"]
        \&
        #2  \arrow[l, shift left, swap, "#4"']
    \end{tikzcd}
} 

\def\eff{\mathrm{eff}}
\def\sp{\mathrm{sp}}
\def\Nil{\mathrm{Nil}}
\def\Jac{\mathrm{Jac}}
\def\add{\mathrm{add}}
\def\tr{\mathrm{tr}}
\def\Ab{\mathrm{Ab}}
\def\loc{\overset{loc}\sim}
\def\teq{\sim_\cT}

\newcommand{\mc}[1]{\mathcal{#1}}

\newcommand{\Tate}{\mathrm{Tate}}

\title{Tate-stable equivalence of motives}

\date{\today}

\author[H.-Y. Lin]{Hsueh-Yung Lin}

\author[P. Sechin]{Pavel Sechin}

\author[E. Shinder]{Evgeny Shinder}

\begin{document}

\begin{abstract}

We study the quotient category
of integral Chow motives by
the subcategory of Tate motives.
Two motives are called Tate-stably equivalent if they become
isomorphic in this category.
We work out basic properties of Tate-stable equivalence, including
connection to numerical integral motives, and
study invariants under Tate-stable equivalence. 
We obtain various characterizations of Tate-stable equivalence for Chow motives of
curves, Severi--Brauer varieties and more general projective homogeneous varieties.

\end{abstract}

\maketitle

\tableofcontents

\section{Introduction}

\subsection{Stabilization for Chow motives of Severi--Brauer varieties and genus one curves}

The focus of this paper are 
certain stabilization results in
the category of integral Chow motives $\CM[\kk]$ over a field $\kk$.
Conjecturally, the category of 
rational Chow motives
$\CM[\kk] \otimes \QQ$
satisfies the Krull--Schmidt theorem (see e.g. \cite[\S2]{Goettsche}), 
however it is easy to give
examples when Krull--Schmidt fails for $\CM[\kk]$.
We provide  geometric instances of this phenomena, over fields that are not algebraically closed.

Our results are related to some  conjectures in the Grothendieck ring of varieties $\rK_0(\Var_\kk)$ with Bittner's blow up presentation \cite{Bittner2004}: 
generators are isomorphism classes $[X]$ of smooth projective varieties, and relations are generated by 
$[\wt{X}] - [X] = [E] - [Z]$ for a smooth blow up $\wt{X} \to X$ with center $Z \subset X$ and exceptional divisor $E$.
By the blow up formula for Chow motives we get a ring homomorphism
\[
\mu\colon \rK_0(\Var_\kk) \to \rK_0(\CM[\kk])
\]
where $\rK_0(\CM[\kk])$ is the Grothendieck ring of the additive monoidal category $\CM[\kk]$ of Chow motives. 

We first consider Severi--Brauer varieties.
We say that Severi--Brauer varieties 
$X$, $X'$ over $\kk$ are \emph{Amitsur equivalent} if $\dim(X) = \dim(X')$ and the corresponding
Brauer classes $\alpha_X, \alpha_{X'} \in \Br(\kk)$ generate the same subgroup in $\Br(\kk)$.
The famous Amitsur conjecture \cite{Amitsur} predicts that Amitsur equivalent varieties are birational.
We propose the following conjecture.

\begin{conjecture}[Motivic Amitsur Conjecture]\label{conj:SB}
If $X$, $X'$ are Amitsur equivalent Severi--Brauer varieties, then $[X] = [X']$ in $\rK_0(\Var_\kk)$.
\end{conjecture}

Note that for Amitsur equivalent Severi--Brauer varieties $X$, $X'$,
the product $X \times X'$ is a locally trivial projective bundle
over both factors, hence
we have $[X \times \P^n] = [X \times X'] = [X' \times \P^n]$ for $n = \dim(X) = \dim(X')$. In particular, the difference $[X] - [X']$
is at least vanishing modulo the class $\bL = [\bA^1]$.
Our first main result is the motivic characterization of Amitsur equivalence, which provides evidence for Conjecture \ref{conj:SB}.

\begin{theorem}[see Theorem \ref{th:SB_amitsur_tate}]
\label{thm:intro-SB}
Let $X$, $X'$ be Severi--Brauer varieties over $\kk$. Then the following conditions are equivalent:
\begin{renumerate}
\item $X$ and $X'$ are Amitsur equivalent;
\item We have an isomorphism of Chow motives $\rM(X) \oplus \rM(\P^n) \simeq \rM(X') \oplus \rM(\P^n)$.
\end{renumerate}
\end{theorem}

Note that it is a result of Karpenko that 
if $X$ and $X'$ are Severi--Brauer varieties of the same dimension, then 
$\rM(X) \simeq \rM(X')$ if and only if
$\alpha_{X'} = \pm \alpha_X$~\cite[Criterion~7.1]{Karpenko2000Criteria}.
Thus the smallest dimensional Severi--Brauer varieties $X$, $X'$ with non-isomorphic Chow motives but satisfying the condition of Theorem \ref{thm:intro-SB} are twisted forms of $\P^4$.

\medskip

Next we consider another class of varieties for which we obtain similar stabilization phenomena.

\begin{theorem}[Theorem~\ref{thm:ell-torsors}, Proposition~\ref{prop:genus_1_curves_isom_motives}]\label{thm:intro-g1}
Let $C$, $C'$ be geometrically connected smooth projective
genus one curves over $\kk$. 
\begin{renumerate}
\item We have $\rM(C) \simeq \rM(C')$ if and only if $C$, $C'$ are isomorphic.
\item The following conditions are equivalent
\begin{renumerate}
\item[(a)] $C$ and $C'$ are derived equivalent: $\Db(C) \simeq \Db(C')$;
\item[(b)] There is an isomorphism of Chow motives $\rM(C) \oplus \rM(\P^1) \simeq \rM(C') \oplus \rM(\P^1)$;
\item[(c)] There is an isomorphism $C' \simeq \ul{\Pic}^j(C)$, where $j$ is coprime to the index of $C$.
\end{renumerate}
\end{renumerate}
\end{theorem}

The equivalence of (a) and (c) is a result of \cite{Antieau2017Derived}.
Over an algebraically closed field conditions (a), (b), (c) are equivalent to $C \simeq C'$; see Example \ref{ex:curves-k-bar} for (b) in the case of arbitrary curves.
Thus Theorem \ref{thm:intro-g1} is most interesting over fields which are not algebraically closed.

In the follow up paper \cite{LSS-K3} we prove an analog to (ii)(a)$\implies$(b) implication for derived equivalent K3 surfaces. 
Conjecturally derived equivalence of K3 surfaces is related to the so-called L-equivalence \cite{KuznetsovShinder-Leq}, \cite{Meinsma-counterexample}.
Recall that smooth projective varieties $X$, $Y$ are called L-equivalent if $\bL^m([X] - [Y]) = 0$ in the Grothendieck ring $\rK_0(\Var_\kk)$ for some $m \ge 1$.
Motivated by the L-equivalence conjecture for K3 surfaces \cite[Conjecture 1.5]{Meinsma-counterexample}, 
and Theorem \ref{thm:intro-g1} we propose the following conjecture. 

\begin{conjecture}\label{conj:g1}
If $C$, $C'$ are L-equivalent genus one curves, then they are derived equivalent.
\end{conjecture}

Examples of L-equivalent genus one curves were constructed in~\cite{ShinderZhang}. 
{Conjecture \ref{conj:g1}
would follow from the existence of canonical 'atomic' semiorthogonal decompositions of derived categories, as constructed for surfaces in \cite{ElaginSchneiderShinder}, as the canonical pieces of the decomposition would give rise to a motivic measure from $\rK_0(\Var_\kk)$ that  sends $\bL$ to $1$. 
 
Let us note that while Theorem~\ref{thm:intro-SB} generalizes to other projective homogeneous varieties (see \ref{sec:failure_krull_schmidt} below)
and Theorem~\ref{thm:intro-g1} generalizes to K3 surfaces, there is no natural, even conjectural, class of varieties, 
for which
such stabilization should take place. Instead we focus on the theoretical foundation for these phenomena which we call \emph{Tate stabilization}.

\subsection{The Tate-stable category $\CM[\kk]/\cT$ and integral numerical motives $\CMnum[\kk]$}

Let $\cT \subset \CM[\kk]$ be
the full subcategory  consisting of Tate motives,
that is, direct sums of the objects $\Z(j)$ for $j \in \Z$.
We consider the ideal $\cI_{\cT}$ of morphisms in $\CM[\kk]$ that factor through an object from $\cT$. 
The quotient category $\CM[\kk] / \cT$ has the same objects as $\CM[\kk]$ and
\[
\Hom_{\CM[\kk]/\cT}(M, N) = 
\Hom_{\CM[\kk]}(M, N) \;\big/\; \cI_{\cT}(M, N).
\]

It follows immediately from the definition of composition of correspondences
that
for smooth projective varieties $X$, $Y$ the subgroup 
$\cI_{\cT}(M(X), M(Y)) \subseteq \CH^{\dim Y}(X \times Y)$ 
is generated by \emph{decomposable cycles}, i.e. cycles of the form $\alpha \times \beta$ where
$\alpha \in \CH^*(X)$, $\beta \in \CH^*(Y)$. This means that the
Tate-stable category encodes
the ``transcendental'' part of the motive $\rM(X)$.

\begin{example}\label{ex:mot_curves_alg_closed}
If $C$ and $C'$ are curves over an algebraically closed field $\kk$, then quotienting out the decomposable cycles has the following effect:
\[\begin{aligned}
\Hom_{\CM[\kk]}(\rM(C), \rM(C')) &\simeq  \underbrace{\Pic(C) \oplus \Pic(C')}_{\cI_{\cT}}
\oplus
\underbrace{\Hom(\rJ(C), \rJ(C'))}_{\Hom_{\CM[\kk]/\cT}}
\\
\end{aligned}\]
\end{example}

A different quotient category of the category of Chow motives, that of birational motives, was constructed by Kahn and Sujatha in \cite{KahnSujathaI}. There is no direct relationship between these two quotient categories.

Let us now explain some formal properties of the quotient category $\CM[\kk]/\cT$.
We begin with the following standard algebra observation about the quotient construction.

\begin{proposition}[see Proposition~\ref{pro-Tstabequiv}]
Let $M, N \in \CM[\kk]$. Then $M$ and $N$ become isomorphic 
in $\CM[\kk]/\cT$ if and only if $M \oplus T \simeq N \oplus T'$ for some $T, T' \in \cT$.
\end{proposition}

If the equivalent conditions of this proposition hold we say that $M$ and $N$ are \emph{Tate-stably equivalent}. Thus Theorems \ref{thm:intro-SB} and \ref{thm:intro-g1} provide examples of Tate-stably equivalent motives which are in general not isomorphic.

\medskip

We will see that some invariants of transcendental nature are preserved under Tate-stable equivalence.

\begin{theorem}[see 
Lemma \ref{lem:Ftr-computation} and
Example~\ref{ex:functors_modulo_Tates}]
Let $X$ and $Y$ be smooth proper varieties over $\kk$ with Tate-stable equivalent motives $\rM(X)$ and $\rM(Y)$. 
Then  $X$ and $Y$ have the same index, and there are canonical isomorphisms
 between the transcendental cohomology groups, Amitsur groups and the transcendental Brauer groups of $X$ and $Y$, respectively.
\end{theorem}

To explain the next result we introduce the invariant $\Tate(-)$ which to a Chow motive $M$ assigns the direct sum
\[
\Tate(M) := \bigoplus \Z(i)^{\oplus r_i}
\]
where $r_i = \rank \CH^i_{\num}(M)$ is the rank of the numerical Chow group.

\begin{theorem}[Fundamental theorem of Tate-stable equivalence, Theorem~\ref{thm:Tate-main}]\label{thm:fundam-intro}
If $M$ and $N$ are Tate-stably    isomorphic, then $M \oplus \Tate(N) \simeq N \oplus \Tate(M)$.
\end{theorem}

This explains why in Theorems \ref{thm:intro-SB} and \ref{thm:intro-g1} the corresponding Tate motives appear as direct summands.
On the other hand, in certain situations, such as for derived equivalent K3 surfaces and for projective homogeneous varieties,
there can be further cancellations and Tate motives of smaller rank may be sufficient, see Theorem~\ref{th:tate_phv_inner} and \cite{LSS-K3}.

To prove Theorem \ref{thm:fundam-intro} we need to pass to the category of \emph{integral numerical motives} $\CMnum[\kk]$ which is defined analogously to the category of Chow motives with morphisms between $\rM_{\num}(X)$ and $\rM_{\num}(Y)$
given by the integral numerical Chow groups $\CH^{\dim Y}_{\num}(X \times Y)$. The advantage of 
$\CMnum[\kk]$ is that it has free finitely generated abelian groups as morphisms,
so the standard techniques from representation theory \cite{CurtisReiner}, \cite{Drozd}
apply to give structural results about numerical motives. 
We make use of the following notion.

\begin{definition}
Let 
$M$ and $N$ 
be numerical 
motives. 
We say that $M$ and $N$ are locally equivalent if
\[
M \otimes \Z_{(p)} \simeq N \otimes \Z_{(p)} \text{ for all primes $p$}
\]
\end{definition}

We also consider the Tate-stabilization $\CMnum[\kk]/\cT$ and the corresponding notion of Tate-stable equivalence for numerical motives.
The relationship between Tate-stable equivalence and local equivalence is explained by the following result.
Let $M$ and $N$ be Chow motives.
Consider the following conditions:
\[
\begin{aligned}
(\mathrm{T})\quad & 
\text{$M$ and $N$ are Tate-stably equivalent {and $\Tate(M)\simeq\Tate(N)$}};\\
(\mathrm{T}_{\mathrm{num}})\quad & 
\text{$M_\num$ and $N_\num$ are Tate-stably equivalent {and $\Tate(M)\simeq\Tate(N)$}};\\
(\mathrm{loc})\quad &
\text{$M_\num$ and $N_\num$ are locally isomorphic}.
\end{aligned}
\]

\begin{theorem}[{see Corollaries \ref{cr:num_local_cancelllation},
\ref{cr:tate_equiv_rationally_tate} and
\ref{cr:phv_from_num_to_chow}\,(2)}]
\label{thm:intro-loc}
For Chow motives $M$ and $N$ we have the following.
\begin{renumerate}
\item $(\mathrm{T}) \implies (\mathrm{T}_{\mathrm{num}}) \implies (\mathrm{loc})$ hold unconditionally.   
\item $(\mathrm{T}_{\mathrm{num}}) \implies (\mathrm{T})$ holds if $M$ and $N$ are Chow motives of projective homogeneous varieties.
\item $(\mathrm{loc}) \implies (\mathrm{T}_{\mathrm{num}})$ holds if $M \otimes \QQ$ and $N \otimes \QQ$ are Tate motives
\end{renumerate}
\end{theorem}

Therefore when $M = \rM(X)$ and $N = \rM(X')$ are Amitsur equivalent Severi--Brauer varieties, to prove Tate-stable equivalence in Theorem \ref{thm:intro-SB} it suffices to check $(\mathrm{loc})$ which can be deduced from results of Karpenko \cite{Karpenko1996SeveriBrauer}, \cite{Karpenko2000Criteria}.

\subsection{Tate-stable equivalence of projective homogeneous varieties}
\label{sec:failure_krull_schmidt}

Motives of projective homogeneous varieties with finite coefficients 
have been systematically studied by Chernousov--Merkurjev~\cite{ChernousovMerkurjev2006}, Karpenko~\cite{Karpenko2013UpperMotives}, 
among many others.
However, lifting these results to motives with integral coefficients is not always possible,
as can be seen already from the case of Severi--Brauer varieties~\cite{Karpenko2000Criteria}; see also~\cite{SemenovZhykhovich2015}.

Theorem~\ref{thm:intro-loc} provides a way to remedy this situation. It is well-known that
the isomorphisms of motives of projective homogeneous varieties 
with $\Fp$-coefficients
can be lifted to $\Zp$-coefficients. Thus, whenever two direct summands of projective homogeneous varieties are isomorphic modulo each prime $p$
and also are Tate rationally, we get by~(iii) and~(ii) of Theorem~\ref{thm:intro-loc} 
a Tate-stable equivalence between them. This can be applied, for example,
to generalized Severi--Brauer varieties, isotropic Grassmannians, and their products.

To classify motives that are locally equivalent,
we incorporate 
the concept of \emph{genus} of an object \cite{CurtisReiner}, \cite{Drozd}: 
for $M \in \CMnum[\kk]$ the genus of $M$
is the set of isomorphism classes
\[
\rG(M) = \{ N \in \CMnum[\kk]\colon
N \loc M \}
\]

It is always a finite set, and 
it is easy to see that 
for any Tate motive, $G(T) = \{T\}$. 
However, Theorem~\ref{thm:intro-loc} together with Theorems \ref{thm:intro-SB} and \ref{thm:intro-g1} show that the genus of motives of Severi--Brauer varieties and genus one curves are usually nontrivial. 
For example, the genus of the motive of Severi--Brauer variety contains all the motives of Amitsur equivalent Severi--Brauer varieties. 

In fact, for motives of projective homogeneous varieties the genus is a group,
and we compute it for Severi--Brauer varieties in Theorem~\ref{thm:SB-genus}. The following result relates the group structures of the genus 
and of the Brauer group.

\begin{theorem}[{Theorem~\ref{th:genus_SB}}]\label{thm:SB-addition-intro}
    Let $A, B,C, D$ be Amitsur equivalent central simple algebras over $\kk$, that is $A$, $B$, $C$, $D$ have the same degree and for their Brauer classes we have
    $[B]=r[A]$, $[C]=s[A]$, $[D]=t[A]$ for 
    $r,s, t\in\ZZ$ coprime to the order of $[A]$.
    Then the following isomorphism holds 
    \begin{equation}
        \M(\SB_B)\oplus \M(\SB_C)\simeq \M(\SB_A)\oplus \M(\SB_D),
    \end{equation}
    if and only if $t$ is congruent to $\pm rs$ modulo the period of $A$.
\end{theorem}

Theorem \ref{thm:SB-addition-intro}  presents  
the subgroup of the genus $\rG(\rM(\SB_A))$ consisting
of motives of Amitsur equivalent Severi--Brauer varieties. However the genus
is typically a much larger group, see Theorem \ref{thm:SB-genus}.
For example, if $A$ is a division algebra of prime degree $p$, then $|\rG(\rM(\SB_A))| = (\tfrac{p-1}2)^{p-1}$
but the there are only $\frac{p-1}{2}$ isomorphism classes of motives of Amitsur equivalent Severi--Brauer varieties.

\subsection*{Acknowledgments} 
H.-Y.\,L. was supported by
the Yushan Fellow Program of the Ministry of Education in Taiwan 
(MOE-115-YSFMS-0003-002-P2), 
the National Council for Science and Technology in Taiwan (NSTC 115-2628-M-002-009), and the Asian Young Scientist Fellowship.
P.\,S. was supported by the Deutsche Forschungsgemeinschaft (DFG, German Research Foundation) -- project number 575300506.
E.\,S. was supported by the UKRI Horizon Europe guarantee award `Motivic invariants and birational geometry of simple normal crossing degenerations' EP/Z000955/1.

\subsection*{AI disclosure}

The results of this paper were obtained without any AI assistance. The paper was fully written by the authors.
AI tools were used to locate some references to existing results.

\section{Preliminaries}

\subsection{Quotient categories
and the nilpotent radical for  additive categories}
Let  $\mc{A}$ be an additive category
and $\cI$ a two-sided ideal of morphisms in $\cA$, that is a (non-full) subcategory 
$\cI \subset \cA$ with the same objects as $\cA$ and the subgroups of morphisms
$\cI(M, N)$ for $M, N\in\cA$ which are closed under composition on the left and on the right with morphisms in $\cA$. 
One defines the additive quotient category $\cA/\cI$ together with the additive functor (see e.g. \cite[\S1]{Heller}, \cite{Kelly})
\[
 \mc{A} \to \mc{A}/\cI,
\]
which is the identity on  objects,
and 
$$\Hom_{\mc{A}/\cI}(M, N) = \Hom_{\mc{A}}(M,N)/\cI(M,N).$$
It was observed in~\cite[Lm.~3]{Kelly} that 
an ideal $\cI\subset \cA$
is determined by the collection of the two-sided ideals $\cI(M,M)$ in the ring $\End(M)$ for all objects $M\in\cA$.

We need the following particular case of the quotient construction. Let $\mc{T}\subset \mc{A}$ be an additive full subcategory closed under taking direct summands.
We define $I_{\mc{T}}(M,N)$ as the subgroup of morphisms from $M$ to $N$
that factor through an object of $\mc{T}$ (cf. \cite[Example 1.3.1]{AndreKahn}). Then $\cI_\cT$ is a two-sided ideal and
we denote the quotient category $\cA / \cI_\cT$
by $\cA / \cT$.
For objects $M,N\in\mc{A}$, we write $M\teq N$ 
if the images of $M$ and $N$ in $\cA/\cT$ are isomorphic.
Note that an object $M$ of $\cA$ is in $\cT$ if and only if $\id_M \in \cI_\cT(M,M)$.

There is a useful criterion when two objects of $\mc{A}$ become isomorphic in $\mc{A}/\mc{T}$
that we recall.

\begin{proposition}\label{pro-Tstabequiv}\cite[Theorem 2.2]{Heller}
Assume that $\cA$ is idempotent complete.
Let $M,N \in \cA$. The following conditions are equivalent:
\begin{enumerate}
\item\label{item:stable_isom} $M\teq N$,
\item\label{item:dir_sum_isom} There exist objects $T,Q \in \mc{T}$ such that $M\oplus Q \simeq N \oplus T$ in $\cA$.
\end{enumerate}
\end{proposition}

While the implication (\ref{item:dir_sum_isom})$\Rightarrow$(\ref{item:stable_isom}) is clear,
the other implication
is not immediately obvious and is proved using the following lemma.

\begin{lemma}\label{lm:stable_equiv}
 Let $\cA$ be an idempotent complete additive category. Let $M,N \in \mc{A}$.
Assume that there exist $\alpha\colon M \to N$, $\beta\colon N\to M$, $T\in \mc{T}$
 such that $\id_M - \beta\circ \alpha= v\circ u$, where $M\xto{u} T$, $T\xto{v} M$ and
 $\id_N - \alpha\circ \beta \in 
 \cI_{\mc{T}}(N,N)$.
Then $M$ is a direct summand 
of $N \oplus T$ via the  diagram:
\begin{center}
\begin{tikzcd}[row sep=-0.1cm]
    M \arrow[r, "\alpha"] \arrow[ddr, "u"'] 
    & N \arrow[r, "\beta"] 
    & M \\    
    & \bigoplus & \\
    & T\arrow[uur, "v"'] & 
\end{tikzcd}
\end{center}
and the direct complement of $M$ in $N\oplus T$ is an object of $\mc{T}$.
\end{lemma}
\begin{proof}
We explain the proof from \cite[Theorem 2.2]{Heller}.
Consider the following diagram, where we write $i_M = \alpha \oplus u$, $p_M = \beta + v$, and denote by $i_N$, $p_N$ the embedding and projection for $N$:

\[\xymatrix{
& N \ar@{-->}[dr]^{\beta} & \\
M \ar@{-->}[dr]_{\alpha} \ar[r]^{i_M\;\;\;\;} & N \oplus T \ar[u]^{p_N} \ar[r]_{\;\;\;\;p_M} & M \\
& N \ar[u]_{i_N} &
}\]
We have $p_M i_M = \id_M$.
Both triangles commute modulo $\cI_\cT$, and we compute
\[
i_M p_M \equiv i_N \alpha \beta p_N \equiv i_N p_N \equiv \id_{N \oplus T} \pmod{\cI_\cT}.
\]
It follows that the complementary direct summand $T'$
of $M$ in $N \oplus T$ {satisfies $\id_{T'} \in \cI_\cT(T',T')$, 
so $T'$ is in $\cT$.} 
\end{proof}

\subsection{Nilradical and semi-prime quotient}
In non-commutative algebra, there are several different types of nilradical of a ring. 
Examples include left and right T-radicals, as well as the lower and upper nilradicals \cite{lam1991first}.
One can try to generalize these notions to categories,
and it was explained in \cite{Kelly} that if possible, 
then it can be done in a unique way.
For our purposes the most convenient notion is the following.

\begin{definition}\label{def:strongly_nilpotent_morphism}
    A morphism $f\colon M\to N$ in an additive category $\cA$ is called \textsl{strongly nilpotent},
    if for every collection of morphisms $\{g_i\colon N\to M\}_{i\ge 1}$
    the sequence of morphisms $f_{k+1}:= f_k \circ g_k \circ f_k$, $f_1 := f$,
    eventually vanishes.
\end{definition}

    Note that if for some $M\in\cA$ the endomorphism $f\in \End(M)$ is strongly nilpotent,
    then it is also nilpotent: take $g_i$ to be identities. In fact, strongly nilpotent endomorphisms
    form the so-called lower nilradical $\Nil_*$ (see e.g.~\cite[(10.13)]{lam1991first}), as we now explain.

\begin{proposition}\label{pro-stvslownil}
    Let $\cA$ be an additive category. 
    Strongly nilpotent morphisms in $\cA$ form a two-sided ideal.
    Moreover, for every $M\in \cA$
    an endomorphism $f\colon M\to M$ is strongly nilpotent if and only if $f\in \Nil_*(\End(M))$.
    The ideal of strongly nilpotent elements is the unique two-sided ideal in $\cA$ with this property.
\end{proposition}
\begin{proof}
    It is easy to see that strongly nilpotent morphisms form an ideal in $\cA$.
    The definition of a strongly nilpotent endomorphism agrees with a definition of a strongly nilpotent element of a ring~\cite[p.~1711]{Nielsen2013Bootstrapping},
    and the lower nilradical of a ring consists precisely of its strongly nilpotent elements~[loc.cit.].
    The claim now follows from~\cite[Lemma~3]{Kelly}.
\end{proof}

\begin{definition}\label{def:cat_sp}
    The two-sided ideal of strongly nilpotent elements in an additive category $\cA$
    is called the {\sl nilradical} of $\cA$ and is denoted $\Nil(\cA)$.
    The category $\cA_{\sp}:=\cA/\Nil(\cA)$ is called the {\sl semi-prime quotient} of $\cA$.
\end{definition}
\begin{remark}
    The name of $\cA_{\sp}$ comes from the notion of a semi-prime ring in non-commutative algebra.
    Endomorphism rings of objects in $\cA_{\sp}$ are semi-prime~\cite[10.16]{lam1991first}.
    We warn the reader that our definition of the semi-prime quotient seems different to the one used in \cite{Drozd}.
\end{remark}
\begin{proposition}\label{prop:app-nil-ideals}
    Let $\cA$ be an additive category. Then $\Nil(\cA_{\sp})=0$, 
    {and} for every object $M\in\cA$ 
    every nilpotent (left, right, or two-sided) ideal in $\End(M)$
    lies in the kernel of the map $\End_{\cA}(M)\to \End_{\cA_{\sp}}(M)$.
\end{proposition}
\begin{proof}
    For a ring $R$, it is known that $\Nil_*(R/\Nil_*(R))=0$ -- see, for example, 
    \cite[Example 10.17.d]{lam1991first}.
    Therefore $\Nil(\cA_{\sp})$ on endomorphism of every object is zero, and by \cite[Lemma~3]{Kelly} the whole ideal $\Nil(\cA_{\sp})$ is zero.
    The second claim now follows from~\cite[10.16]{lam1991first}.
\end{proof}

Here are some basic properties of 
$\cA_\sp$ and the functor $\cA \to \cA_\sp$,
which are applications of more general statements proved in~\cite[Section 2]{VishikYagita2007}.

\begin{lemma}\label{lm:sp_lift} 
    Let $\cA$ be an 
    idempotent complete additive category.
    Then the category $\cA_\sp$ is idempotent-complete, 
    and one can lift idempotents along the functor
    \[
    (-)_\sp\colon \cA \to \cA_\sp.
    \]
    Moreover, the above functor
    is conservative,
    and induces a bijection between the sets of isomorphism classes of objects.

    In particular, if for two objects $M,N\in \cA$, $M_{\sp}$ is a direct summand of $N_{\sp}$,
    then $M$ is a direct summand of $N$.   
\end{lemma}
\begin{proof}
    Let $M\in \cA$, then
    the kernel of $\End(M)\to \End(M_{\sp})=\End(M)/\Nil_*(\End(M))$
    consists of nilpotent elements. 
    Therefore the functor $\cA \to \cA_\sp$ satisfies the assumptions $(\star)$ of \cite[p.~587]{VishikYagita2007}.
    By~[loc.cit., Prop.~2.3] one can lift idempotents along this functor: since $\cA$ is idempotent-complete,
    so is $\cA_\sp$. The conservativity is [loc.cit., Lemma~2.1]. 
    The claim about isomorphism classes of objects is [loc.cit., Cor.~2.6].
    
    To prove the last claim, note that if $M_{\sp}$ is a direct summand of $N_{\sp}$ given by the idempotent $\pi$,
    we can lift it to an idempotent of $N$, which defines a direct summand $\wt{M}$ of $N$ such that $\wt{M}_{\sp}\simeq M_{\sp}$.
    The claim about isomorphism classes of objects implies now that $M\simeq \wt{M}$.    
\end{proof}

\subsection{Chow motives}\label{sec:chow_motives}

Let $\kk$ be a field and let $R$ be a commutative ring.
We recall the construction of the additive category $\CM[\kk, R]$  of Chow motives over $\kk$ with coefficients in $R$;
the basic references are \cite{Manin1968}, \cite{Murre-Nagel-Peters}, \cite{Andre-motifs}.
We first define the category of correspondences $\mathrm{Corr}(\kk, R)$. 
Its objects are smooth projective varieties over $\kk$ and the morphisms are
\[
\Hom_{\mathrm{Corr}(\kk, R)}(X, Y) = \bigoplus_{i} \CH^{\dim(Y_i)}(X \times Y_i)\otimes_{\ZZ} R,
\]
where $Y_i$ are connected components of $Y$.
Given two correspondences $\alpha \in \CH^{\dim(Y)}(X \times Y)\otimes_{\ZZ} R$
and $\beta \in \CH^{\dim(Z)}(Y \times Z)\otimes_{\ZZ} R$ their composition is defined by the formula
\[
\beta \circ \alpha = p_{13,*}(p_{12}^*(\alpha) \cdot p_{23}^*(\beta)),
\]
where $p_{ij}$ are the projections from $X \times Y \times Z$ to the respective factors.
The category of effective Chow motives $\CM[\kk, R, ^{\eff}]$ 
is defined as the idempotent completion of $\mathrm{Corr}({\kk}, R)$.
We have the canonical covariant functor $\rM\colon \mathrm{SmProj}_{\kk} \to \CM[\kk, R, ^{\eff}]$
from the category of smooth projective varieties to the category of effective Chow motives.
The object $\rM(X, R)$ is called the motive of $X$ with coefficients in $R$. If the coefficient ring $R$ is clear from the context,
we also denote the motive just by $\rM(X)$.

The category $\CM[\kk, R, ^{\eff}]$ has a monoidal structure extending $\M(X) \otimes \M(Y) = \M(X \times Y)$.
We write $\un = \rM(\Spec \kk )$ for the motive of a point, which is the monoidal unit.

\begin{example}
For any smooth projective variety $X$ we have a canonical morphism $p\colon \rM(X, R) \to \un$. 
Furthermore given a rational point $x \in X(\kk)$, 
we can define a morphism $i_x \colon \un \to \rM(X)$ 
such that $p \circ i_x = \id_\Z$. Thus we can write
$\rM(X) = \un \oplus \rM$.
In particular, for $X = \P^1$, $i_x$ does not depend on the choice of $x$ and 
the complement 
summand to $\un$ is denoted by $\un(1)$ and is called the Tate motive,
i.e.\  $\rM(\P^1) = \un \oplus \un(1)$. 
\end{example}

For $j \ge 0$ we set $\un(j) = \un(1)^{\otimes j}$.
It is a standard calculation that for any $X\in\mathrm{SmProj}_{\kk}$ 
we have
\[
\CH_i(X)\otimes R = \Hom(\un(i), \rM(X, R)) \quad
\CH^i(X)\otimes R = \Hom(\rM(X, R), \un(i))
\]
and for $\alpha \in \CH_i(X)\otimes R$, $\beta \in \CH^i(X)\otimes R$
we have
\[
\beta \circ \alpha = \deg(\alpha \cdot \beta) \in \Hom(\un(i), \un(i)) = R,
\]
where $\deg\colon \CH_0(X)\otimes R\to R$ is the degree-map for the zero-cycles.

It also follows from definitions that $-\otimes \un(1)$ is a fully faithful functor on the category of effective Chow motives.
The final step in constructing Chow motives is formally inverting $\Z(1)$ with respect to the tensor product.
This produces the category of Chow motives $\CM[\kk, R]$ together with objects  $\un(j)$ for all $j \in \Z$
and a fully faithful embedding $\CM[\kk, R, ^{\eff}] \subset \CM[\kk, R]$.
The functor $- \otimes \un(1)$ is an autoequivalence of  $\CM[\kk, R]$.
For our purposes this step is not necessary and we could have worked with the category of effective Chow motives.

{Any ring homomorphism $R\to S$ induces a functor
and $\CM[\kk, R] \xto{\otimes_R S} \CM[\kk, S]$
that sends $\M(X,R)$ to $\M(X,S)$. 
In particular, $\M(X,R)=\M(X)\otimes R$, where $\M(X) = \M(X, \ZZ)$.}

One of the advantages of inverting $\un(1)$ is existence of the duality functor
\begin{equation}\label{eq:duality}
\rD\colon \CM[\kk, R, ^{\opp}]\overset{\simeq} \to \CM[\kk, R]
\end{equation}
which is induced by $\rD(\rM(X)) = \rM(X)\otimes \un(-\dim(X))$
and $\rD(\un(1)) = \un(-1)$.

For the bigger part of this article we will be only concerned
with the integral Chow motives, i.e.\ the category $\CM[\kk, \ZZ]$,
which we denote by $\CM[\kk]$, or if the base field is clear, just by $\CM$.
The unit motive is classically denoted as $\Z$ or $\Z(0)$ in this category,
and the Tate motive and its powers as $\Z(i)$, the convention that we also use.

\begin{example}
By abuse of terminology, we also refer to the direct sums of motives of the form $\Z(j)$ as Tate motives.
Since $\Hom(\Z(i), \Z(j))$ vanishes when $i \ne j$ and is $\Z$ when $i = j$, the subcategory $\cT \subset \CM[\kk]$
of Tate motives is equivalent to that of $\Z$-graded finitely generated free abelian groups via the functors
\begin{align*}
T &\to \CH_*(T) := \bigoplus_{i\in \Z}\Hom(\Z(i), T)
\end{align*}
\end{example}

It would be desirable for the functors $\CH_*(-)$
and $\CH^*(-)$ to admit adjoints; however these adjoints can not exist on $\CM[\kk]$ for formal reasons  because Chow groups are in general not finitely generated. This issue it mitigated by passing to numerical motives where the adjoints do exist, see Lemma \ref{lm:tate_adjunction}. 
For Chow  motives the best we can have is the following result:

\begin{lemma}[cf.~{\cite[Sec.~4]{DeClercqKarpenkoQueguinerMathieu2025}}]\label{lm:H_0_adjoint}
For $M \in \CM[\kk,,^{\eff}]$ set $\rH_0(M) := \CH^0(M)^\vee$; this is a free abelian group of finite rank.
The functor $\rH_0(-) \colon \CM[\kk,,^{\eff}] \to \proj{\Z}$ 
(where $\proj{\Z}$ is the category of finitely generated free abelian groups) admits a right adjoint $A \mapsto A \otimes \Z(0)$.
\end{lemma}

\begin{proof}
For $M \in \CMeff[\kk]$
and $A \in \proj{\Z}$
we have the following natural isomorphisms
    \[
    \Hom_{\proj{\Z}}(\rH_0(M), A) = \rH_0(M)^\vee \otimes A = \CH^0(M) \otimes A = \Hom_{\CMeff[\kk]}(M, A \otimes \Z(0)).
    \]    
\end{proof}

We will use natural transformation 
\begin{equation}\label{eq:eta-Tate0}
\eta\colon \id \to 
\rT_0(-) := \rH_0(-) \otimes \Z(0)
\end{equation}
{that is the unit of the adjunction of Lemma~\ref{lm:H_0_adjoint}.}
By construction for any morphism $\alpha \colon M \to N$ between effective Chow motives we have a commutative diagram
\[\xymatrix{
M \ar[d]_\alpha \ar[r]^{\eta_M\;\;\;\;\;} & \rT_0(M) \ar[d]^{\rT_0(\alpha)} \\
N \ar[r]^{\eta_N\;\;\;\;\;} & \rT_0(N) \\
}
\]

If $M = \rM(X)$ and $N = \rM(Y)$ are motives of connected smooth projective varieties, so that $\alpha \in \CH^{\dim Y}(X \times Y)$, then we have canonical isomorphisms $\rT_0(M) \simeq \Z(0)$ and $\rT_0(N) \simeq \Z(0)$
so that 
\begin{equation}\label{eq:def-multiplicity}
\rT_0(\alpha) \in \Z = \Hom(\Z(0), \Z(0))    
\end{equation}
is the so-called \emph{multiplicity} of $\alpha$
\cite[Section~75]{ElmanKarpenkoMerkurjev2008}.

\medskip

Let us recall some constructions of functors from $\CM[\kk]$.
Tautologically the Chow groups $\CH^i(X) \otimes A$ with coefficients in abelian group $A$ give rise to contravariant functors from $\CM[\kk]$ to abelian groups. Another source functors is various cohomology theories that admit a cycle class map from $\CH^*(X)$ such as \'etale cohomology groups.
One can construct more functors by taking kernels and cokernels of natural transformations. The contravariant functors on $\CM[\kk]$ we will be interested in include
\begin{equation}\label{eq:Pic0M-def}
\Pic^0(M) := \Ker\left(\CH^1(M) \to \rH^2_{\et}(M, \Z_\ell{(1)})\right)
\end{equation}
and assuming that $\chr(\kk) = 0$
\begin{equation}\label{eq:BrM-def}
\Br(M) := \Coker\left(\CH^1(M) \otimes \QQ/\Z \to \rH^2_{\et}(M, \QQ/\Z(1))\right).
\end{equation}
If $M = \rM(X)$, then \eqref{eq:Pic0M-def} and \eqref{eq:BrM-def} coincide with $\Pic^0(X)$ and $\Br(X)$ respectively.
If $\chr(\kk) = p > 0$, then
we {can} replace $\QQ/\Z$ by $\Z_{(p)}/\Z$ in~\eqref{eq:BrM-def} 
 {to} detect the coprime to $p$ part of the Brauer group.

\section{Numerical motives and Tate-stable equivalence}\label{sec:tate-stable_equivalence}

\subsection{Numerical and semiprime motives}

We fix a field $\kk$ and consider the category $\CM[\kk] = \cM(\kk,\ZZ)$
of integral Chow motives. If the base field is clear we will usually denote it simply by $\CM$.

Recall that an element $\alpha \in \CH^i(X)$ is called \emph{numerically trivial} if $\deg(\alpha \cdot \beta) = 0$ for all $\beta \in \CH_i(X)$. For example, any torsion class is numerically trivial.
 The numerically trivial elements, considered as morphisms in $\CM[\kk]$ form 
 an ideal which we denote $\cI_{\num}$.
We define the category of numerical motives $\CMnum = (\CM / \cI_{\num})^\natural$, where $\natural$ denotes the idempotent-completion.
For a ring $R$, we define $\CMnum[\kk, R]$ as the idempotent completion of $\CMnum[\kk]\otimes R$. 
We will mostly
use this construction when $R$ is flat over $\ZZ$, namely, when $R = \Z_{(p)}$ and $R = \QQ$.

We write $\CH_i^{\num}(X) = \Hom({\Z(i), \rM_{\num}(X)})$
and $\CH^i_{\num}(X) = \Hom(\rM_{\num}(X), \Z(i))$
for the numerical Chow groups.
By definition we have a non-degenerate but typically not unimodular pairing
$\CH_i^{\num}(X) \otimes \CH^i_{\num}(X) \to \Z$.

\begin{example}
If $\kk = \CC$, the cycle class map $\CH^i(X) \to \rH^{2i}(X, \Z)$ identifies 
numerical Chow groups $\CH^i_{\num}(X)$ with subquotients of $\rH^{2i}(X, \Z)$.
If $C$ is a curve, then $\CH^i_{\num}(C) = \Z$ when $i = 0, 1$ and is zero otherwise. If $X$ is a surface, then nontrivial numerical Chow groups are
\[
\CH^i_{\num}(X) = \begin{cases}
 \Z & {i = 0, 2}\\
 \NS(X)/\mathrm{tors} & {i = 1}
\end{cases}
\]
\end{example}

We also consider $\CMsp[\kk,R] = \CM[\kk, R] / \Nil(\CM[\kk,R])$ (see Definition~\ref{def:cat_sp}). 

\begin{proposition}\label{prop:Msp_to_Mnum}
Let $R$ be any ring.
The morphism groups in $\CMnum[\kk,R]$ are free $R$-modules of finite rank. 
Furthermore if $R$ is flat over $\ZZ$,
we have $\mathrm{Nil}(\CMnum[\kk,R]) = 0$, in particular the quotient functor $\CM[\kk, R] \to \CMnum[\kk, R]$ factors as
\begin{equation}\label{eq:diagram-sp-num}
\xymatrix{
\CM[\kk,R] \ar@{->>}[rr]
\ar@{->>}[dr] && (\CM[\kk]/\cI_{\num})\otimes R \ar@{^{(}->}[r] & \CMnum[\kk,R] \\
& \CMsp[\kk,R] \ar@{->>}[ur] & &
}\end{equation}
\end{proposition}
\begin{proof}
The morphism groups in $\CMnum(\kk, \ZZ)$ are torsion-free by definition. 
They have finite rank because that is true rationally, see e.g.~\cite[Theorem 1]{Jannsen}.
The claim about $\CMnum[\kk,R]$ follows by base change of coefficients.

By \cite[Lemma 3]{Kelly} to show that $\Nil(\CMnum[\kk, \ZZ]) = 0$ it suffices to check that for every object $M \in \CMnum[\kk,\ZZ]$
the nilradical $\Nil_*(\End(M))$ is zero. 
Since $\CMnum[\kk,\ZZ]$ has torsion-free morphism groups, it suffices to show that $\End(M)_{\QQ}$ is a semisimple $\QQ$-algebra,
cf.~\cite[Example 10.17.e]{lam1991first}.
This is true again by Jannsen's theorem. 
Thus $\Nil(\CMnum[\kk, \ZZ]) \subset \cI_{\num}$ which gives the diagram for integral motives,
{and by base change the case of $R$-motives follows using flatness of $R$.}
\end{proof}

It is expected that $\CMsp(\kk,\QQ)\isom \CMnum(\kk,\QQ)$,
however, integrally the situation is different. The category $\CM$ contains torsion objects \cite{Vishik-torsion},
and so does $\CMsp$, since the functor $\CM\to \CMsp$ does not kill any objects.
However, $\CMnum$ does not contain any torsion objects, as the morphism groups in it are free finitely generated abelian groups.
It seems to be an interesting question to understand the morphisms in $\CMsp$: are they finitely generated,
do  they coincide with numerical groups modulo torsion? For example, one can show the following.

\begin{proposition}\label{prop:num_chow_in_Msp}
    Numerical Chow groups are represented by Tate motives in $\CMsp$:
    \[
        \Hom_{\CMsp}(\M(X),\Z(i)) =\CH^i_{\num}(X), \quad         \Hom_{\CMsp}(\Z(i), \M(X)) =\CH_i^{\num}(X).
    \]
\end{proposition}
\begin{proof}
    We only consider the morphisms to $\Z(i)$, morphisms from $\Z(i)$ can be handled in a similar way.
    Let $f\colon \M(X)\to \Z(i)$ be a numerically trivial element,
    and we need to show that it is strongly nilpotent. Let $g_1, g_2,\ldots $ be a sequence of morphisms $\Z(i)\to \M(X)$.
    Then $f_2:=f\circ g_1 \circ f$ vanishes, since $g_1\circ f \colon \Z(i)\to \Z(i)$ is zero, as $f$ is numerically trivial.
\end{proof}

In Theorem~\ref{th:phv_semiprime_num} we prove a nontrivial result 
that when restricted to motives of projective homogeneous varieties,
the semi-prime quotient coincides with the numerical motives. 
An obvious statement however is that restricting
\eqref{eq:diagram-sp-num}
to the subcategory $\cT \subset \CM$ of Tate motives gives an equivalence $\cT \simeq \cT_{\sp} \simeq \cT_{\num}$. Indeed, 
nonzero morphisms between Tate motives can not be essentially nilpotent or numerically trivial.

One of the many technical advantages of the category $\CMnum$ is the following simple result which does not hold for $\cT \subset \CM$ because Chow groups are in general not finite dimensional.

\begin{lemma}\label{lm:tate_adjunction}
The inclusion functor $\mc{T} \subset \CMnum$ admits
left and right adjoint functors $\Tate^*$ and $\Tate_*$:
\[
\Tate_*(M) = \bigoplus_{i \in \Z} \Hom(\Z(i), M) \otimes \Z(i)
\]
\[
\Tate^*(M) = \bigoplus_{i \in \Z} \Hom(M, \Z(i))^{\vee} \otimes \Z(i)
\]
For any object $M$ there exist (a noncanonical) isomorphism $\Tate_*(M) \simeq \Tate^*(M)$.
\end{lemma}
\begin{remark}
    These adjoints exist also for $\mc{T} \subset\CMsp$ in view of Proposition~\ref{prop:num_chow_in_Msp}.
\end{remark}

We write $\Tate(M)$ for the isomorphism class of both
$\Tate_*(M)$ and $\Tate^*(M)$.

\begin{proof}
The fact that $\Tate_*$ is the right adjoint to the inclusion
boils down to the functorial isomorphism for a free abelian group $A$ of finite rank
\[
\Hom_{\CMnum}(A \otimes \Z(0), M)
\simeq \Hom_{\Ab}(A, \Hom_{\CMnum}(\Z(0), M)).
\]

The category $\CMnum$ is equivalent to its opposite via the duality functor induced from \eqref{eq:duality}, which preserves $\cT$. Since $\Tate^* = \rD \circ \Tate_* \circ \rD$ 
it formally follows that $\Tate^*$ is the left adjoint to the inclusion.

Existence of an isomorphism 
$\Tate_*(M) \simeq \Tate^*(M)$
is equivalent to $\rank(\CH_i^{\num}(M)) = \rank(\CH^i_{\num}(M))$
which follows from existence of a nondegenerate intersection pairing between these two groups.
\end{proof}

\subsection{Tate-stable category}

We work with ideals $\cI_{\cT}$, $\cI_{\cT_{\sp}}$, $\cI_{\cT_{\num}}$ in $\CM$, $\CMsp$ and $\CMnum$ respectively. 
We refer to elements of these ideals as \emph{decomposable cycles}.
To explain this, let 
$X, Y$ be connected smooth projective varieties.
An element $f\in \CH^{\dim Y}(X\times Y)=\Hom(\M(X), \M(Y))$ is decomposable, i.e. factors through a Tate motive,  
if and only if it has the form
$\sum_i a_i \times b_i$ for $a_i\in\CH^*(X)$, $b_i\in \CH_*(Y)$.

\begin{definition}
Define the {\sl Tate-stable category} of Chow motives 
(resp., of semiprime or numerical Chow motives)
as the quotient
$$ \CM/\mc{T} \quad  (\textrm{resp.,\ } \CMsp/\mc{T}_{\sp} \textrm{\ or\ } \CMnum/\mc{T}_{\num}).$$
Two motives are called {\sl Tate-stably equivalent} if their images in the Tate-stable category are isomorphic.
\end{definition}

\begin{example}
Let $C$, $C'$ be curves over an algebraically closed field $\kk$. Then 
\[
\Hom_{\CM}(C, C') = \Pic(C \times C') \simeq \Pic(C) \oplus \Pic(C') \oplus \Hom(\Jac(C), \Jac(C')).
\]
Here the first two summands are precisely the decomposable cycles hence
\[
\Hom_{\CM/\cT}(C, C') = \Hom(\Jac(C), \Jac(C')).
\]
\end{example}

Let us explain how to compare invariants of Tate-stably equivalent motives.
First recall the following cancellation result.

\begin{theorem}[Evans Cancellation Theorem] \label{thm:Tate-stable-local}
Let $M, N\in \CM$.
Assume that $M\teq N$ 
and  $\Tate(M)\simeq \Tate(N)$. 
Then  $M\otimes \Zp\simeq N\otimes \Zp$ for all primes $p$.
In particular $M \otimes \QQ \simeq N \otimes \QQ$.
\end{theorem}
\begin{proof}
For each Tate motive $\Zp(i)$, the 
endomorphism ring $\End(\Zp(i)) = \Zp$ is local, hence
the result holds by
\cite[Lemma 8]{RumpAAbCat}
or
\cite[Theorem~2]{Evans1973KrullSchmidt}.
\end{proof}

\begin{proposition}\label{prop:torsion_invariants_tate_stable}
Let $F$ be a covariant or contravariant additive functor from
$\CM[\kk]$
that takes values in $\QQ$-vector spaces, 
in torsion abelian groups, {or in finitely generated abelian groups}.
Let $M,N \in \CM[\kk]$ be Tate-stably equivalent integral Chow motives 
such that $\Tate(M)\simeq \Tate(N)$.
Then there exists a (non-canonical) isomorphism
$F(M) \simeq F(N)$.
\end{proposition}
\begin{proof}
We apply Theorem \ref{thm:Tate-stable-local}.
Since $M \otimes \QQ \simeq N \otimes \QQ$, the result for $\QQ$-vector space valued functors follows immediately.
Assume now that $F$ takes values in torsion abelian groups.
Every torsion abelian group canonically decomposes
as a direct sum of its $p$-primary torsion subgroups over primes $p$ hence we can  assume that $F(M)$ and $F(N)$ are $p$-primary torsion.
In this case the result follows from Theorem \ref{thm:Tate-stable-local}.
{Finally, since every finitely generated abelian group
is canonically the direct sum of its torsion subgroup and a free abelian group,
the last statement follows from the previous ones.}
\end{proof}

\begin{example}
Let $M$, $N$ be Tate-stably equivalent Chow motives
such that $\Tate(M) \simeq \Tate(N)$.
Then by Proposition \ref{prop:torsion_invariants_tate_stable}, using \eqref{eq:BrM-def} when $\chr(\kk) = 0$, we obtain $\Br(M) \simeq \Br(N)$ but this isomorphism is noncanonical. If $\chr(\kk) = p > 0$, the same conclusion holds for the
coprime to $p$ part of the Brauer group.
\end{example}

It follows by definition that any additive functor 
from $\CM[\kk]$
to an additive category
that
vanishes
on $\cT$,
uniquely factors
through $\CM[\kk]/\cT$.
This applies for example to the 
$\Pic^0(-)$ functor \eqref{eq:Pic0M-def}.
We have a more general way of descending functors from Chow motives to the Tate-stable category, which we formulate for effective Chow motives.
{Tate-stable equivalence of motives implies a canonical isomorphism between the values of these functors on them,
in contrast to Proposition~\ref{prop:torsion_invariants_tate_stable}.}

Let $\cT^\eff = \CMeff[\kk] \cap \cT$ be 
the full subcategory  consisting of the direct sums of the motives $\ZZ(i)$, $i\ge 0$.
Since effective Tate morphisms
admit no nontrivial maps to $\Z(i)$ with $i < 0$,
we have a fully faithful embedding
\[
\CMeff[\kk] / \cT^\eff \subset \CM[\kk] / \cT.
\]
In particular, for effective Chow motives, being Tate-stable equivalent in  $\CMeff[\kk]$
or in $\CM[\kk]$ is the same thing.
Let $\cA$ be an abelian category and
$F\colon (\CMeff)^{\opp}\to \cA$ be an additive functor.
We construct two new functors associated to $F$:
the Amitsur functor of $F$, denoted 
$\Am_F$ 
and the transcendental part $F^\tr$ of $F$.

For the Amitsur functor we set
for any $M \in \CMeff[\kk]$
\begin{equation}
\label{eq:AmF-def}
\Am_F(M) = \Ker\left(F(\rT_0(M)) \xrightarrow{F(\eta_M)} F(M)\right)
\end{equation}
where $\eta$ and $\rT_0$ are defined in \eqref{eq:eta-Tate0}.
Thus $\Am_F(-)$ is a contravariant 
additive
functor from $\CMeff$ to $\cA$. It is easy to see that for all $n \ge 0$ we have
$\Am_F(\P^n) = 0$,
hence $\Am_F$ descends
to a functor from
$\left(\CMeff[\kk] / \cT\right)^\opp$
which we still denote by $\Am_F$.
This functor generalizes the Amitsur
functor defined by Liedtke \cite{Liedtke}, see
Example~\ref{ex:functors_modulo_Tates}~(ii) below.

Assume now that objects of $\cA$ admit arbitrary sums of subobjects; this holds automatically when $\cA$ admits infinite direct sums, or when $\cA$ is Noetherian.
The transcendental part of $F$ is defined by
\begin{equation}
\label{eq:Ftr-def}
F^{\tr}(M) = \Coker \left(\sum_{M \to T} F(T) \to F(M)\right)
\end{equation}
where the sum is taken over all morphisms from $M$ to Tate motives $T \in \cT$.
Since $F^{\tr}(T) = 0$ for any effective Tate motive, $F^{\tr}$ descends to a functor from $\left(\CMeff[\kk] / \cT\right)^\opp$.
For many types of functors \eqref{eq:Ftr-def}
can be rewritten in the form analogous to \eqref{eq:AmF-def}:

\begin{lemma}
\label{lem:Ftr-computation}
If $F(\Z(i)) = 0$ for all $i > 0$, then 
\[
F^{\tr}(M) \simeq \Coker(F(\rT_0(M)) \to F(M)).
\]
\end{lemma}
\begin{proof}
By assumption on $F$ we can write
\[
F^{\tr}(M) = \Coker \left(\sum_{M \to \Z(0)} F(\Z(0)) \to F(M)\right)
\]
over all morphisms $\phi \colon M \to \Z(0)$.
By adjunction any such $\phi$ factors through $\rT_0(M)$, which gives the result.
\end{proof}

Replacing $\cA$ by $\cA^{\opp}$, the same discussion applies to covariant functors $F \colon \CMeff[\kk] \to \cA$. 
In that case $\Am_F(-)$ will be a quotient functor of $F(\rT_0(-))$
and assuming that $\cA$ admits arbitrary intersections of subobjects,
$F^{\tr}(-)$ will be a subfunctor of $F(-)$ defined by
\[
F^{\tr}(M) = \bigcap_{M \to T} \Ker(F(M) \to F(T))
\]
over all morphisms $M \to T$, with $T \in \cT$.

\begin{example}\label{ex:functors_modulo_Tates}
The following invariants are functors on the quotient category $\CMeff/\cT^\eff$.
\begin{renumerate}
\item If $\kk \subset \CC$
and $F(M) = \rH^{*}(M_{\CC}, \Z)$, then $\Am_F = 0$ and
$F^{\tr}(\rM(X))$ is the quotient of $\rH^*(X_{\CC}, \Z)$ by the images of all algebraic classes defined over $\kk$. 

\item If $F = \Br(-)$ (see \eqref{eq:BrM-def}), then 
$\Am_{\Br}(-)$
extends the usual Amitsur group defined by Liedtke \cite{Liedtke} for connected smooth projective varieties as
\[
\Am(X) = \Ker(\Br(\kk) \to \Br(X))
\]
and by Lemma \ref{lem:Ftr-computation} the transcendental part $\Br^{\tr}$
extends the transcendental Brauer group
\[
\Br^{\tr}(X) = \Coker(\Br(\kk) \to \Br(X)).
\]
Note that if $\Br(\kk) = 0$ (which holds e.g.\ if $\kk$ is a finite field, algebraically closed field or $\kk = F(t)$ for an algebraically closed field $F$), then
$\Am(-) = 0$ and
$\Br(-) = \Br^{\tr}(-)$.

\item If $F = \CH_0(-)$ and $X$ is geometrically connected, then $\CH_0^{\tr}(\rM(X)) \subset \CH_0(X)$ is the subgroup of degree zero cycles.
On the other hand using Lemma \ref{lem:Ftr-computation}
we have for any $M \in \CMeff[\kk]$
\begin{equation}\label{eq:index-group}
\cI nd(M) := \Am_{\CH_0}(M) = \Coker(\CH_0(M) \to \rH_0(M))
\end{equation}
which we call the \emph{index group} of $M$. If $X$ is a geometrically connected variety, $\rH_0(X) = \Z$, 
and $\Ind(\rM(X)) = \Z / \ind(X)$.

\end{renumerate}    
\end{example}

For any effective integral Chow motive $M$, we have the index functor $\cI nd_M\colon \Field/\kk\to Ab$
from the category of field extensions of $\kk$ 
to the category of abelian groups
that sends $K$ to $\cI nd(M_K)$. 
Two motives $M_1$ and $M_2$ are called \emph{index-equivalent}
if their index functors are isomorphic. 
If $M_1=\M(X_1)$, $M_2=\M(X_2)$ for smooth projective varieties $X_1, X_2$ over $\kk$,
then we say that $X_1$ and $X_2$ are index-equivalent.

\subsection{Fundamental theorem of Tate-stable equivalence}

In this subsection we compare
the quotient categories
$\CM / \cT$,
$\CMnum / \cT_{\num}$ 
and $\CMsp/\cT_{\sp}$
that fit in the commutative diagram induced by \eqref{eq:diagram-sp-num}:
\[\xymatrix{
\CM \ar@{->}[rr] \ar@{->}[ddd] \ar@{->}[dr] & & \CMnum \ar@{->}[ddd] \\
& \CMsp \ar@{->}[d] \ar@{->}[ur] & \\
& \CMsp/\cT_{\sp} \ar@{->}[dr] & \\
\CM/\cT \ar@{->}[rr] \ar@{->}[ur] & & \CMnum/\cT_{\num}  \\
}\]
We will use it to deduce the following theorem.

\begin{theorem}[Fundamental theorem of Tate-stable equivalence]
\label{thm:Tate-main}

If $M$ and $N$ are objects in $\CM$ (resp. $\CMsp$, $\CMnum$) that are Tate-stably equivalent,
then
\[
M \oplus \Tate(N) \simeq N \oplus \Tate(M).
\]
\end{theorem}

\begin{lemma}\label{lm:numerical_endo}
For any $M, N \in \CM$ we have
\[
\cI_{\cT}(M, N) \cap \{\text{numerically trivial cycles}\} \subset \Nil(M, N)
\]
\end{lemma}
\begin{proof}
Assume that $f$ is a correspondence in the left-hand side and write
$f = vu$ for $u \in \Hom(M, T)$ and $v \in \Hom(T, N)$ with Tate motive $T$.
Let $g_1, g_2 \in \Hom(N, M)$. Then the morphism
$ug_1fg_2v \in \End(T)$ is zero since it is numerically trivial.
It follows that $fg_1fg_2f=0$.
\end{proof}

\begin{lemma}\label{lm:tate_stable_num_lift}
Let $M, N\in \CM$, and let  $\alpha \in \Hom(M, N)$, $\beta \in \Hom(N, M)$ be morphisms such that $\id_{M} - \beta\alpha \in \cI_\cT(M, M)$.
If 
$\id_{M} - \beta_{\num}\alpha_{\num}$ factors
via a given Tate motive $T$, then there exists a motive $P$ such that
$M \oplus P \simeq N \oplus T$.
Furthermore, if in addition $\alpha, \beta$ are Tate-stable equivalences, then $P$ is also a Tate motive.
\end{lemma}
\begin{proof}
By assumption, there exist  $u\colon M_{\num}\to T_{\num}$, $v\colon T_{\num}\to M_{\num}$,
such that the composition 
$$M_{\num} \xto{({\alpha_{\num}} , u)} N_{\num}\oplus T_{\num} \xto{({\beta_{\num}}, v)} M_{\num}$$ 
is the identity.
Let $u', v'$ be any lifts of $u, v$ to $\CM$.
Consider the morphism 
\[
\gamma = \id_M - \beta\alpha - v'u' \in \End(M).
\]
By construction we have $\gamma \in \cI_\cT(M, M)$ and since $\gamma$ is also numerically trivial,  by Lemma \ref{lm:numerical_endo}
it is strongly nilpotent, i.e. $\gamma_{\sp} = 0$. This means that the image  $M_{\sp} \in \CMsp$ is a direct summand in $N_{\sp} \oplus T_{\sp}$. 
The complementary direct summand is Tate if $\alpha$, $\beta$ are Tate-stable equivalences, 
by Lemma~\ref{lm:stable_equiv}. 
Finally, direct sum  decompositions always lift from $\CMsp$ to $\CM$ by Lemma \ref{lm:sp_lift}.
\end{proof}

\begin{lemma}\label{lem:factor-TateM}
Let $M \in \CMnum$.
If $\alpha \in \End(M)$ factors through a Tate motive, then it factors through $\Tate(M)$.    
\end{lemma}

\begin{proof} 
    Suppose that $\alpha$ has a factorization $M \xto{u} T \xto{v} M$
    through a Tate motive $T$. Since $\Tate^*$ is the left adjoint of 
    $\cT \hto \CMnum$, necessarily
    $u \colon M \to T$ factorizes through $\Tate(M)$. 
\end{proof}

\begin{proof}[Proof of Theorem \ref{thm:Tate-main}]
By assumption there exist $\alpha \in \Hom(M, N)$
and $\beta \in \Hom(N, M)$ such that $\id_M - \beta\alpha \in \cI_\cT(M, M)$ and
$\id_N - \alpha\beta \in \cI_\cT(N, N)$.
By Lemma \ref{lem:factor-TateM} the  image of $\id_M - \beta \alpha$ in $\CMnum$ factors through $\Tate(M)$. By Lemma \ref{lm:tate_stable_num_lift} we have
\[
M \oplus P \simeq N \oplus \Tate(M)
\]
with some Tate motive $P$. By applying $\Tate_*(-)$ to both sides we get $P \simeq \Tate(N)$.
\end{proof}

If the motives $M, N$ in Theorem~\ref{thm:Tate-main} contain Tate summands,
then the conclusion can be strengthened, as we now explain in the special case when $\Tate(M)\simeq \Tate(N)$.

\begin{corollary}\label{cor:Tate-st-cancellation}
Assume that $M$ and $N$ are Tate-stable equivalent Chow motives such that $\Tate(M) \simeq \Tate(N)$.
Assume that $M \simeq M' \oplus Q$ with a Tate motive $Q$.
Then
\[
M \oplus \Tate(M') \simeq N \oplus \Tate(M').
\]
\end{corollary}
\begin{proof}
We apply Theorem \ref{thm:Tate-main} to Tate-stable equivalent motives $M'$ and $N$ to get
\[
M' \oplus \Tate(N) \simeq N \oplus \Tate(M').
\]
Since $M \oplus \Tate(M') = M' \oplus Q \oplus \Tate(M') = M' \oplus \Tate(M) = M' \oplus \Tate(N)$
the result follows.
\end{proof}

\begin{example}\label{ex:curves-k-bar}
Let $\kk$ be an algebraically closed field.
Let $C$, $C'$ be curves over 
$\kk$
such that
the motives $\rM(C)$ and $\rM(C')$
are Tate-stable equivalent.
We have $\Tate(\rM(C)) = \Tate(\rM(C')) = \Z \oplus \Z(1)$.
We can write $\rM(C) \simeq M' \oplus \Z \oplus \Z(1)$ with $\Tate(M') = 0$. Corollary \ref{cor:Tate-st-cancellation}
implies that $\rM(C) \simeq \rM(C')$.
\end{example}

\section{Curves and elliptic surfaces}

In this section, all curves are smooth and projective over $\kk$.
For a curve $C$ over $\kk$ we denote by $\Pic_{C/\kk}$ the relative Picard functor \cite{Kleiman2005}
that sends a $\kk$-scheme $T$ to the abelian group $\Pic(C\times_\kk T)/\Pic(T)$.
In particular, for a field extension $K$ of $\kk$ we get $\Pic_{C/\kk}(K)=\Pic(C_K)$.
The sheafification of this relative Picard functor in the \'etale topology
is denoted by $\Picf[](C)$. It is a group scheme with the connected component $\Picf[0](C)$,
which is an abelian variety, if $C$ is geometrically connected.

\subsection{Tate-stable equivalence for curves}

The next result expresses Tate-stable equivalence for curves in terms of their Picard functors, considered 
as functors on the category $\Field/\kk$ of all field extensions of $\kk$; see Appendix \ref{app:Picard} for more details about these functors.

\begin{theorem}\label{thm-Tatecurve}
Let $C$, $C'$ be geometrically connected curves over $\kk$.
The following conditions are equivalent: 
\begin{renumerate}
    \item $\rM(C) \sim_{\cT} \rM(C')$
    \item $\rM(C) \oplus \rM(\P^1) \simeq \rM(C') \oplus \rM(\P^1)$
    \item 
    $\Pic_{C/\kk} \oplus \Z \simeq \Pic_{C'/\kk} \oplus \Z$ 
    as functors $\Field/\kk \to \Ab$.
    \item $C$ and $C'$ are index-equivalent and we have an isomorphism of Picard schemes
    $\Picf[1](C)\simeq \Picf[j](C')$  
    for $j$ coprime to $\ind(C) = \ind(C')$. 
\end{renumerate}
In (iv), one can replace the index-equivalence assumption by
$\ind(C) = \ind(C')$ together with
$$\ind(C_{\kk(C')}) = 1 \text{ and } \ind(C'_{\kk(C)}) = 1.$$
\end{theorem}

We first prove the implications 
from Tate-stable equivalence of curves.

\begin{proof}[Proof of $(i) \Longleftrightarrow (ii) \implies (iii) \implies (iv)$]
    Since both $C$ and $C'$ are geometrically connected curves,
    we have $$\Tate(\rM(C)) \simeq \Tate(\rM(C')) \simeq \rM(\P^1).$$
    Thus the equivalence between (i) and (ii) follows 
    from Theorem~\ref{thm:Tate-main}.

    Assume that (ii) holds. 
    Write $X = C \sqcup \P^1$ and $X' = C' \sqcup \P^1$,
    and let $\Gamma \in \CH^1(X \times X')$ be a correspondence realizing
    $\rM(C) \oplus \rM(\P^1) \simeq \rM(C') \oplus \rM(\P^1)$.
    Then for every field extension $L/\kk$,
    the base change 
    $$\Gamma_L \in 
    \CH^1(X_L \times_L X'_L)$$ 
    of $\Gamma$ induces
    an isomorphism ${\Gamma_L}_* : \CH^1(X_L) \eto \CH^1(X'_L)$
    which is functorial under field extensions $L'/L$.
    This implies (iii).

    We prove that (iii) implies (iv). 
    By Proposition~\ref{pro-PictoPicf}, (iii) gives rise to an isomorphism of group schemes over $\kk$
     \begin{equation}\label{eqn-PicZiso}
         \Picf(C) \oplus \ZZ \simeq \Picf(C') \oplus \ZZ,
     \end{equation}
    which extends $\Pic_{C/\kk} \oplus \Z \simeq \Pic_{C'/\kk} \oplus \Z$.
    Since the index functor of $C$ defined by \eqref{eq:index-group} is isomorphic to
    $$L / \kk \mapsto 
    \frac{\ZZ \oplus \ZZ}{\Ima\left(\Pic(C_L) \oplus \ZZ \to \Picf(C_L)(L) \oplus \Z \xto{\deg} \ZZ \oplus \ZZ\right)},$$
    {from~(\ref{eqn-PicZiso}) we get that} $C$ and $C'$ are index-equivalent.
     
    From~\eqref{eqn-PicZiso}, we also obtain
    $\underline{\Pic}^1(C) \simeq \underline{\Pic}^j(C')$
    and $\underline{\Pic}^1(C') \simeq \underline{\Pic}^k(C)$
    for some integers $j$ and $k$.
    Let $d$  
    be the index of $C$, which is also the index of $C'$ by the above. 
    Let $\gd = d/\gcd(j,d)$. 
    Then
    $$\underline{\Pic}^{\gd}(C) 
    \simeq \underline{\Pic}^{\gd j}(C'),$$
    which restricts to an isomorphism of functors
    $$\Pic^\gd_{C/\kk} \simeq \Pic^{\gd j}_{C'/\kk}.$$
    Since $d=\ind C'$ divides $\gd j$ by construction, $ \Pic^{\gd j}_{C'/\kk}(\kk)$ is non-empty.
    Hence $\Pic^\gd_{C/\kk}(\kk)$ is non-empty, and therefore $d\mid \gd$. By construction $\gd\mid d$,
    and thus $\gd=d$ and $\gcd(j,d)=1$.
\end{proof}

Before we prove the remaining implication
(iv) $\implies$ (i), let us first explain how
(iv) produces a correspondence between $C$ and $C'$,
which will be the cycle giving Tate-stable equivalence.

\begin{lemma}\label{lem-PicffromPic} 
Let $C$ and $C'$ be geometrically connected curves.
If $\ind(C'_{\kk(C)}) = 1$, 
then every isomorphism $\Picf[1](C)\isom \Picf[j](C')$
is induced by a class $\alpha\in \Pic(C\times C')$ of multiplicity $\rT_0(\alpha) = j$.
\end{lemma}

See \eqref{eq:def-multiplicity}
for the definition of the multiplicity of a cycle.
Explicitly, for $\alpha \in \Pic(C \times C')$, the multiplicity $\rT_0(\alpha)$ equals the degree of intersection of $\alpha_{\ol{\kk}}$ with the vertical class $o \times C'$
for $o \in C(\ol{\kk})$.

\begin{proof}
    Let $u\in \Picf[j](C')(\kk(C))$ be the image of the diagonal point $\delta_C$.
    Since $\ind(C'_{\kk(C)})=\ind(C_{\kk(C)})=1$ by assumption, 
    we have
    $\Pic(C'_{\kk(C)}) = \Picf[](C')(\kk(C))$
    and $u$ comes from $u' \in \Pic^j(C'_{\kk(C)})$. By lifting it to $\Pic(C'\times C)$
    we obtain the needed class.
\end{proof}

\begin{proof}[Proof of $(iv) \implies (i)$ 
in Theorem~\ref{thm-Tatecurve}]
    The isomorphism $\Picf[1](C)\simeq \Picf[j](C')$ in (iv)
    induces an isomorphism $\Picf[k](C)\simeq \Picf[kj](C')$ for all $k\in\Z$.
    By taking $k$ with $kj\equiv 1 \bmod \ind C'$ and using that the period of $C'$ divides the index of $C'$
    we get that 
    $\underline{\Pic}^1(C') \simeq \underline{\Pic}^k(C)$,
    where $k$ is coprime to $\ind C=\ind C'$ . 
    By Lemma~\ref{lem-PicffromPic}, these isomorphisms are induced by
    $\ga \in \Pic(C \times C')$ and $\gb \in \Pic(C' \times C)$,
    which give rise to morphisms
    $$\ga : \M(C) \to \M(C') \quad \text{ and } \quad \gb : \M(C') \to \M(C).$$
    of multiplicity $j$ and $k$ respectively.

    Since $\gb \circ \ga$ and $\ga \circ \gb$ induce automorphisms on
    {$\Picf[0](C)$ and $\Picf[0](C')$} respectively, and
    $\rT_0(\gb \circ \ga) = T_0(\ga \circ \gb) = jk$ is coprime to $\ind(C) = \ind(C')$,
    we deduce from Lemma~\ref{lem-critAutMC} below
    that both $\gb \circ \ga$ and $\ga \circ \gb$ are invertible
    in $\CM/\cT$, hence $\ga$ realizes $\M(C) \sim_\cT \M(C')$.
\end{proof}

\begin{lemma}\label{lem-critAutMC} 
    Let $f \in \End_{\CM}(\M(C))$ such that 
    $f_*\colon \Picf[0](C) \eto \Picf[0](C)$
    and 
    the multiplicity $\rT_0(f)$ is coprime to $\ind C$.
    Then $f$ is invertible in $\CM/\cT$.
\end{lemma}

\begin{proof}
    Let us write $t_0(f)$ for the image of $\rT_0(f)$ in $\Z / \ind C$. It is easy to see that $t_0(f)$ only depends on the Tate-stable equivalence class of $f$.
    First we show that the kernel of the ring homomorphism 
    $$\rho\colon \End_{\CM/\cT}(\M(C)) 
    \to \End_{\AV_k}(\Picf[0](C)) \times (\ZZ/\ind C)$$
    defined by $\rho(g) = (g_*, t_0(g))$
    consists of nilpotent elements.
    Let $g \in \ker \rho$. 
    Since $t_0 (g) = 0$, we can
    represent $g$ by $\Gamma \in \CH^1(C \times C)$ such that
    $\Gamma|_{\kk(C)} \in \Pic^0(C\times_\kk {\kk(C)})$.
    We have
    $$(\Gamma \circ \Gamma)|_{C_{\kk(C)}} = (\Gamma_{\kk(C)})_*(\Gamma|_{\kk(C)}) \in \CH^1(C\times_{\kk} {\kk(C)}),$$
    where $\Gamma_{\kk(C)} \in \CH^1(C_{\kk(C)} \times_{\kk(C)} C_{\kk(C)})$
    is the extension of scalars of $\Gamma$.
    As $g$ acts trivially on $\Picf[0](C)$ and $\Gamma|_{\kk(C)} \in \Pic^0(C\times_k {\kk(C)})$,
    we have $(\Gamma_{\kk(C)})_*(\Gamma|_{\kk(C)}) = 0$.
    The localization sequence for Chow groups implies
    the following exact sequence:
    \[
        0\to \pr_2^*\CH^1(C) \to \CH^1(C\times C)\to \CH^1(C\times_k \kk(C))\to 0,
    \]
    and therefore $\Gamma \circ \Gamma$ lies in the subgroup $\pr_2^*(\CH^1(C))$ and it is decomposable.
    Hence $g^{\circ 2} = 0$ in $\End_{\CM/\cT}(\M(C))$.

    We now show that $f$ is invertible in $\CM/\cT$. 
    Note that $\End_{\AV_k}(\Picf[0](C))$ is a
    free $\Z$-module of finite rank.
    Let $P \in \Z[t]$ be the characteristic polynomial of 
    $$f_* \circ : \End_{\AV_k}(\Picf[0](C)) \to \End_{\AV_k}(\Picf[0](C)).$$
    Since $f_*$ is invertible, we have $P(0) = \pm 1$.
    So for any $R \in 1 + t\ZZ[t]$, there exists $Q \in \ZZ[t]$
    such that
    $$tQ(t) = 1 \mp R(t)P(t),$$
    where the sign is opposite to the sign in $P(0) = \pm 1$.
    {Let $d \cnec T_0(f)$, which is coprime to $\ind C$ by  assumption.
    Let $m \in \ZZ$ be an inverse of $d$ modulo $\ind C$,
    and choose $$R(t) = 1 - mt$$ 
    and the corresponding $Q(t)$ as above. Thus, $R(d)$ is divisible by $\ind C$,
    and hence $dQ(d)\equiv 1 \bmod \ind C$.} 

    {Let $h \cnec Q(f) \in \End_{\CM}(\M(C))$. 
    Since $\rT_0 : \End_{\CM}(\M(C)) \to \ZZ$ is a ring homomorphism,
    we have 
    $$\rT_0(fh - \id) = dQ(d) - 1,$$
    and hence $t_0(fh - \id)=0$ by the above.
    On the other hand,}
    by Cayley--Hamilton, we have
    $P(f_*) = 0$, so
    $$f_* \circ Q(f_*) =  Q(f_*) \circ f_* = \id 
    \in \End_{\AV_k}(\Picf[0](C)).$$
    {Hence $fh-\id$ acts trivially on $\Picf[0](C)$.} 
    {Thus, $fh - \id \in \ker(\rho)$}, and hence it is nilpotent by the first part of the proof.
    It follows that
    $fh$ is invertible, and therefore $f$ is invertible.
\end{proof}

\ssec{Curves of genus one}

\begin{theorem}\label{thm:ell-torsors}
Let $C$, $C'$ be curves of genus one over $\kk$.
The following conditions are equivalent: 
\begin{renumerate}
    \item $\rM(C) \sim_{\cT} \rM(C')$,
    \item  
    $C' \simeq \Picf[d](C)$,
    for some integer $d$ coprime to $\ind C$,
    \item  
    $C' \simeq \Picf[d](C)$ is a fine moduli space for degree $d$ line bundles on $C$,
    \item There is a derived equivalence $\Db(C) \simeq \Db(C')$.
\end{renumerate}
\end{theorem}
\begin{remark}
    For genus one curves the motives $\M(C)\simeq\M(C')$ are isomorphic if and only if $C\simeq C'$ (see Proposition~\ref{prop:genus_1_curves_isom_motives} below).
    Hence the theorem provides non-trivial examples of Tate-stable equivalences.
\end{remark}

Equivalence of (ii), (iii), (iv) is a result of \cite{Antieau2017Derived}; we provide the full proof for completeness.

\begin{proof}
By Theorem~\ref{thm-Tatecurve}, (i) implies (ii). 
We show that (ii) implies (iii). 
By assumption, the torsor $\Picf[d](C)_{\kk(C')}\simeq C'_{\kk(C')}$ is split.
Since $d$ is coprime to the index of $C$, $\Picf[d](C)_L$ and $C_L$ generate the same subgroup in $H^1(L,E_L)$ for $E:=\Picf[0](C)$
and any field extension $L/\kk$.
Thus, if $\Picf[d](C)_L$ is split, then so is $C_L$. In particular, $C_{\kk(C')}$ is also a trivial torsor, and hence $\ind C_{\kk(C')}=1$.
Therefore by Lemma~\ref{lem-PicffromPic},
$C'\simeq\ul{\Pic}^1(C') \simeq \ul{\Pic}^d(C)$
is induced by $\ga \in \Pic(C' \times C)$ of multiplicity $d$, 
which is thus a universal line bundle of degree $d$ over $C\times \Picf[d](C)$.

Now we show that (iii) implies (iv).
Let $\cL$ be a universal bundle on $C \times C'$.
We will show that $\cL$ induces an equivalence $\Phi_\cL : \Db(C) \eto \Db(C')$.
By~\cite[Lemma 2.12]{OrlovFMAb}, we can assume that $\kk$ is algebraically closed.
We write $C = E$ and $C' = \Picf[d](E)$ for some elliptic curve $E$ 
with origin $o \in E$. Consider the composition of equivalences
$$\Phi : \Db(E) \eto \Db(\Picf[0](E)) \eto \Db(\Picf[d](E)),$$
where the first one is induced by the Poincar\'e line bundle $\cP$~\cite{MukaiAb},
and the second one induced by the isomorphism $\Picf[0](E) \eto \Picf[d](E)$
sending $L$ to $L \otimes \cO(d \cdot o)$.
By construction, the Fourier--Mukai kernel which defines $\Phi$ 
is a universal line bundle
$\cL'$ on $E \times \Picf[d](E)$, so 
$\cL \simeq \cL' \otimes \pr_1^* \cK$
for some line bundle $\cK$ on $E$.
It follows that $\Phi_\cL = \Phi \circ( - \otimes \cK)$, which is an equivalence.

Finally we show that (iv) implies (i).
 Let $\cE\in \Db(C\times C')$ be the Fourier--Mukai kernel that induces the equivalence $\Db(C)\xto{\sim} \Db(C')$,
    and let $\cE' = \cE^\vee[1]$ be the inverse kernel.
    We write 
    $$\ch([\cE]) = (r,\alpha,\delta) \in \CH^*(C\times C')_\QQ,$$
    where $\ch$ denotes the Chern character, $r$ is an integer, 
    $\alpha=c_1(\cE)$ is the image of an integral class in $\CH^1(C\times C')_{\QQ}$,
    and $\delta \in \CH^2(C\times C')_\QQ$.
    We have $\ch([\cE'])= (-r,\alpha^t,-\delta^t)$.
    To prove (i),
    it suffices to prove that $\alpha^t \circ \alpha \in \Pic(C\times C)$
    induces an automorphism of $\M(C)$ in the category $\CM/\mc{T}$, 
    and similarly for $\alpha \circ \alpha^t$.

    By applying the Grothendieck--Riemann--Roch theorem and noticing that the Todd classes for genus-one curves are trivial,
    we deduce $\ch(\cE')\circ \ch(\cE)=\id_{\M(C)_\QQ}$. 
    The graded component of degree $1$ of this equation yields
    \begin{equation}\label{eq:curve_RR}
        \alpha^t \circ \alpha 
        - r \left( {p_1}_*\delta^t \times 1_C\right) 
        - r \left( 1_C\times {p_2}_*\delta \right) 
        = \id_{\M(C)_\QQ}         
    \end{equation}
    in $\CH^1(C\times C)_\QQ$.
    
    It follows by applying~\cite[(1.3) and Lemma 5~(1)]{KollarELW} to $p_2\colon C\times C'\to C'$
    that 
    $$\Ind(C') \ | \ \chi(\cE)$$   
    (note that in the notation of loc.cit.\ $\mathrm{elw}_0(C')=\mathrm{elw}_1(C')=\Ind (C')$, as $g(C')=1$).
    Since $g(C)=g(C') = 1$, {by the Grothendieck--Riemann--Roch theorem} $\chi(\cE)= \deg({p_2}_*\delta)$.

    So there exists $z \in \CH_0(C')$ such that
    $$\deg z = r \cdot  \deg({p_2}_*\delta).$$ 
    We now show that the morphism 
    \[
    n:= \alpha^t \circ \alpha - \id - z\times 1 -   1 \times z 
    \]
    is nilpotent in $\CM$,
    which suffices for the claim, since $z\times 1$ and $ 1 \times z$  
    are decomposable morphisms
    that vanish in the category $\CM/\mc{T}$.

    The morphism $\Pic(C\times C) \to \Pic(\ol{C\times C})$ is injective, so it suffices to check the nilpotence of
    the image $\ol{n}$ of $n$ in $\Pic(\ol{C\times C})$. 
    By our choice of degrees of decomposable cycles in $n$, the  equation~\eqref{eq:curve_RR} implies that 
    $$\ol{n}_\QQ \circ \ol{n}_\QQ = 0,$$
    i.e.\ $\ol{n}\circ \ol{n}$ is torsion. 
    It follows that $\ol{n}\circ \ol{n}$ is decomposable,
    because 
    $$\Pic(\ol{C\times C})_{tors} \subset \pr_1^* \Pic^0(\ol{C}) \oplus \pr_2^* \Pic^0(\ol{C}),$$
    cf.~Example~\ref{ex:mot_curves_alg_closed}.
    We conclude by Lemma~\ref{lm:numerical_endo} that 
    $\ol{n} \circ \ol{n}$ is nilpotent, and hence $\ol{n}$ is nilpotent,  which finishes the proof of (i).
\end{proof}

We explain now that the motives of genus $1$ curves are not isomorphic, unless curves are isomorphic.

\begin{proposition}\label{prop:genus_1_curves_isom_motives}
    Let $C, C'$ be genus $1$ curves over $\kk$.
    The following conditions are equivalent:
    \begin{enumerate}
        \item $\M(C)\simeq \M(C')$
        \item $\Picf(C)$ and
        $\Picf(C')$ are isomorphic as group schemes over $\kk$
        \item $C\simeq C'$
    \end{enumerate}
\end{proposition}

\begin{proof}
    (1) $\implies$ (2). Applying $\Hom(-,\ZZ(1))$ to the isomorphism of motives, we get 
    an isomorphism of $\Pic_{C/\kk}(\kk)$ and $\Pic_{C'/\kk}(\kk)$ as abelian groups.
    Moreover, this is functorial with respect to base change along any $\kk$-scheme $T$,
    and therefore induces an isomorphism between relative Picard functors $\Pic_{C/\kk}$, $\Pic_{C'/\kk}$.
    By sheafification we get that $\Picf(C)$ and $\Picf(C')$ are isomorphic as $\kk$-group schemes.

(2) $\implies$ (3). The assumption implies that the connected components of the unit $\Picf[0](C)$, $\Picf[0](C')$
    are isomorphic as well, and hence we get an isomorphism on the quotients 
    \[
         \Picf(C)/\Picf[0](C)\simeq \Picf(C)/\Picf[0](C')
    \]
    which are constant functors $\ZZ$, and hence this isomorphism is the multiplication by $\pm 1$.
    Therefore, either $C\simeq \Picf[1](C)$ is isomorphic to $\Picf[1](C')\simeq C'$ or to $\Picf[-1](C')\simeq C'$,
    and the claim now follows.

    The implication (3) $\implies$ (1) is trivial.
\end{proof}

\subsection{Elliptic surfaces over algebraically closed fields}

\begin{theorem}\label{th:elliptic_surfaces}
    Let $\kk$ be an algebraically closed field.
    Let $S,S'$ be smooth projective surfaces over $\kk$ together with surjective maps
    $\pi\colon S\to \P^1_\kk$, $\pi'\colon S'\to \P^1_\kk$  whose generic fibers $C, C'$ are genus $1$ curves over $\kk(t)$.
    If $C, C'$ satisfy equivalent conditions of Theorem~\ref{thm:ell-torsors},
    then $\M(S)$ and $\M(S')$ are Tate-stably equivalent.
\end{theorem}
\begin{remark}
    Under the assumptions of the theorem
    and suppose that both $S$ and $S'$ are relatively minimal over $\P^1_\kk$,
    the surfaces $S,S'$ are derived equivalent
    \cite[Theorem 1.1]{Bridgeland-elliptic}. However
    not all derived equivalence for elliptic surfaces are of this form \cite[Theorem 1.2]{MeinsmaShinder}.
\end{remark}

    In the following proof we use the categories of relative Chow motives over a base,
    which we briefly recall. Let $B$ be a smooth variety over $\kk$,
    one can define the category $\CMsm[B]$ of smooth relative motives verbatim as in Section~\ref{sec:chow_motives} 
    (see e.g.\ \cite[Sec.~1]{DeningerMurre1991}, \cite[Sec.~2]{Vishik-Zainullin}): 
    for every smooth projective morphism $X\to B$ there
    is a motive $\M(X/B) \in \CMsm[B]$.
    Moreover, one can consider another category $\CM[B]$, as defined in~\cite[Def.~2.8]{CortiHanamura2000},
    where for every smooth $\kk$-variety $X$ and any projective morphism $f\colon X\to B$ there is a well-defined motive $\M(X/B) \in \CM[B]$.
    There is a fully faithful functor $\CMsm[B] \to \CM[B]$,
    and the morphisms in both categories can be describes as follows:
    \[
        \Hom(\M(X/B), \M(Y/B)) = \CH_{\dim X}(X\times_B Y),
    \]
    where $X, Y$ are both assumed to be irreducible.
    Note that if $B$ is the spectrum of a field $K$, then $\CMsm[B] =\CM[B]=\CM[K]$ described in Section~\ref{sec:chow_motives}.
    We define the Tate motive $\Z_B(j) \in \CM[B]$ in the usual way, and then
    \[
    \begin{aligned}
    \Hom(\Z_B(j), \rM(X/B)) &= \CH_{\dim(B) + j}(X)\\    
    \Hom(\rM(X/B), \Z_B(j)) &= \CH^j(X).
    \end{aligned}
    \]
We define Tate-stable equivalence in $\CM[B]$ in the same way as in $\CM[\kk]$.

We will use the following functors
between the categories of relative motives:     \begin{enumerate}
        
        \item If $p\colon B\to \Spec \kk$ is projective,
        there exists a functor $p_*\colon \CM[B] \to \CM[\kk])$
        that sends $\M(X/B)$ to $\M(X)$
        and on the morphisms acts as follows:
        \[
            \Hom(\M(X/B),\M(Y/B))=\CH_{\dim X}(X\times_B Y) \xto{d_*} \CH_{\dim X}(X\times_k Y) = \Hom(\M(X), \M(Y)),
        \]
        where $X, Y$ are irreducible and $d\colon X\times_B Y \to X\times_\kk Y$ is the canonical closed embedding.

        \item If $j\colon U\to B$ is an open embedding,
        then there is a functor $j^*\colon \CM[B]\to \CM[U]$
        that sends $\M(X/B)$ to $\M(X\times_B U/U)$,
        and acts as pullback on the morphisms.
    \end{enumerate}

\begin{proposition}[Vishik--Zainoulline]
\label{prop:VZ}
 Assume that $B$ is a smooth irreducible $\kk$-variety, let $\eta$ be its generic point.
 There exists a full functor 
        \[
           \CMsm[B]\to \CM[\kk(B)],
        \]
        that sends $\M(X/B)$ to $\M(X_\eta)$
        and its kernel is a nilpotent ideal.
        Given smooth projective morphisms $X\to B$, $Y\to B$
        and an isomorphism or a Tate-stable equivalence between $\M(X_\eta)$ and $\M(Y_\eta)$,
        where $X_\eta$, $Y_\eta$ are the generic fibers, one can lift it
        to an isomorphism, respectively, a Tate-stable equivalence in $\CMsm[B]$.
\end{proposition}
\begin{proof}
For the first statement see \cite[Lemma~3.2]{Vishik-Zainullin} together with \cite[Sec.~3.5]{GilleToAppear}. 
 Let \[
 \M(X_\eta)\oplus T^\eta_1 \xisom{f^\eta} \M(Y_{\eta})\oplus T^\eta_2
 \] 
 be an isomorphism for some Tate motives $T^\eta_1, T^\eta_2$ over $\kk(B)$.
Let $T_1, T_2$ the Tate motives over $B$ that restrict to $T^\eta_1, T^\eta_2$, respectively.
Consider any lift $f$ of $f^\eta$ to a morphism $\M(X/B)\oplus T_1\to \M(Y/B)\oplus T_2$ in $\CMsm(B)$.
It follows from \cite[Lm.~2.1]{VishikYagita2007} that $f$ is an isomorphism
(note that the assumption of loc.cit.\ that the functor is surjective on the isomorphism classes of objects is not used in the proof of that lemma).
This proves the second claim of the proposition, as one can take $T_i^\eta$ (and therefore $T_i$), $i=1,2$, 
to be zero in the case of an isomorphism of the motives $\M(X_\eta)$ and $\M(Y_\eta)$.
\end{proof}

\begin{proof}[Proof of Theorem~\ref{th:elliptic_surfaces}]
Let $U \subset \P^1$ be a dense open subset
such that both $\pi$ and $\pi'$
are smooth over $U$;
let $Z = \P^1 \setminus U$.
    By assumption we have a Tate-stable equivalence of motives $\M(C), \M(C')$ 
    that by Proposition \ref{prop:VZ}
    can be lifted to a Tate-stable equivalence of relative motives
    \[
    \pair{\M(S_U/U)}{\M(S'_U/U)}{\alpha_U}{\beta_U}
    \]
    in $\CMsm[U]$.
    Thus, both
    $\beta_U \alpha_U - \id$ and
    $\alpha_U \beta_U - \id$ factor through a Tate motive.

    We lift these morphisms to $\CM[\P^1]$.
    Let $\alpha \in \CH_2(S\times_{\P^1} S')$, $\beta \in \CH_2(S\times_{\P^1} S')$ be any elements
    that restrict to $\alpha_U$ and $\beta_U$ over $U$.
    By the localization sequence for Chow groups we can write
    \begin{equation}\label{eq:betaalphadelta}
    \beta\alpha - \id = \delta + \tau, \quad
    \alpha\beta - \id = \delta' + \tau'
    \end{equation}
    where $\delta$, $\delta'$ are decomposable (i.e. factor through a Tate motive in $\CM[\P^1)]$) and $\tau$, $\tau'$ are supported over $Z \subset \P^1$.
    We apply the functor $p_*\colon \CM[\P^1] \to \CM[\kk]$ to \eqref{eq:betaalphadelta}. Note that $p_*$ sends Tate motives to Tate motives (because $\rM(\P^1)$ is Tate), hence $p_*(\delta)$, $p_*(\delta')$ factor through a Tate motive in $\CM[\kk]$.

    It remains to prove that $p_*(\tau)$, $p_*(\tau')$ are decomposable. We check this for $\tau$. 
    By assumption $\tau \in \CH_2(S \times_{\P^1} S)$ is supported over $Z$, and we can assume that it is contained in a single fiber over a point $z \in Z$.
    The group
    \[
    \CH_2(S_z \times S_z)
    \]
    is a free abelian group generated by the products of components of the fiber $S_z$.
    It follows that $p_*(\tau)$ is a decomposalbe cycle.
    The same argument applies to $p_*(\tau')$.
\end{proof}

\section{Local equivalence 
and motives of projective homogeneous varieties}
\label{sec:tate_vs_local}

\subsection{Local equivalence for numerical motives}

We need some results on direct sum decompositions for numerical motives.
Since the morphism groups in the category $\CMnum = \CMnum(\kk, \ZZ)$ are finitely generated,
every object in it has a decomposition into a direct sum of
finitely many indecomposable objects.
This decomposition is in general not unique, however, the situation is easier with local coefficients.

\begin{proposition}\label{prop:local_finite_coeff}
The following holds for numerical motives.
\begin{renumerate}
\item     
The category $\CMnum[\kk, \FF_p]$ is Krull--Schmidt.
\item
    For two objects $M, N \in \CMnum[\kk, \Z_{(p)}]$ 
    the following conditions are equivalent:
    \begin{enumerate}
        \item[(1)] $M\simeq N$;
        \item[(2)] $M\otimes \mathbb{F}_p \simeq N\otimes  \mathbb{F}_p$;
        \item[(3)] $[M]=[N]$ in $\rK_0(\CMnum[\kk, \Z_{(p)}])$.
    \end{enumerate}
\end{renumerate}
\end{proposition}

Note that there exist
$\Z_{(p)}$-linear additive categories coming from representation
theory
that are not 
Krull--Schmidt, 
see e.g. \cite{JohnstonRumynin},
and we do not expect
$\CMnum[\kk, \Z_{(p)}]$
to be Krull--Schmidt either, cf.~\cite[Remark 23]{ChernousovMerkurjev2006}.

\begin{proof}
(i) To see that $\CMnum[\kk, \FF_p]$ is Krull--Schmidt, it suffices to show that the endomorphism ring of an indecomposable object $M$ 
is local (see e.g.\ \cite[Th.~4.2]{Krause};
cf.\ \cite[Ch.~I, Th.~3.6]{Bass1968}), {which follows since this ring is finite.}
{Indeed,} let $r \in \End_{\CMnum[\kk, \FF_p]}(M)$.
Since this is a finite ring, we have $r^m = r^n$
for some positive integers $m$ and $n$ such that $n \ge 2m$.
So $r^{2N} = r^N$ for some positive integer $N$.
Since $M$ is indecomposable and $\CMnum[\kk, \FF_p]$ is idempotent-complete, either $r$ is invertible or $r^N = 0$.
In the latter case $1- r$ is invertible.

\noindent{(ii)}      The implication (1)$\implies$(3) is  trivial.

(3)$\implies$(2). There exists $X\in \CMnum[\kk, \Z_{(p)}]$
    such that $M\oplus X \simeq N\oplus X$. By taking the images in $\CMnum[\kk, \FF_p]$
    and using (i) we get the claim.
    
    (2)$\implies$(1). By  assumption, there exist $f\colon M\to N$, $g\colon N\to M$
    such that $g\circ f-\id \in (p)\End(M)$, $f\circ g-\id \in (p)\End(N)$.
    However, the Jacobson radicals of $\End(M)$ and of $\End(N)$ contain $p$~\cite[Corollary 5.9]{lam1991first}, 
    and therefore both $g\circ f$
    and $f\circ g$ are isomorphisms~\cite[Lemma 4.1]{lam1991first}, 
    from which the claim follows.

\end{proof}

\begin{corollary}\label{cr:num_local_cancelllation}
    Let $M, N, N'\in \CMnum[\kk, \Z_{(p)}]$.
    If $M\oplus N\simeq M\oplus N'$, then $N\simeq N'$.
\end{corollary}
\begin{proof}
This holds by the (3)$\implies$(1) implication in Proposition \ref{prop:local_finite_coeff}.
\end{proof}

\begin{definition}\label{def:local-isom}
Let us say that $M, N \in \CMnum[\kk, \Z]$ are locally isomorphic 
if we have $M\otimes \Zp \simeq N\otimes \Zp$ 
for all primes $p$,
or equivalently $M\otimes\Fp \simeq N\otimes \Fp$ for all primes $p$.
We denote the local isomorphism of numerical motives by $M \loc N$.
\end{definition}

For an object $A$ of an additive category $\cA$,
denote by $\add(A)$ the full subcategory of $\cA$ whose objects 
are direct summands of $A^{\oplus n}$, $n\in\mathbb{N}$.

\begin{lemma}[cf.~{\cite[Proof of Lemma 2.2]{Efimov-Leq}}]\label{lm:local_lies_add}
Let $M, N \in \CMnum[\kk, \Z]$.
If for all primes $p$, we have $N \otimes \Z_{(p)} \in \add(M \otimes \Z_{(p)})$,
then $N \in \add(M)$.
In particular,  $M \loc N$ implies
$\add(M)=\add(N)$.
\end{lemma}
\begin{proof}
Let $I\subseteq \End(N)$, $I_p\subseteq \End(N\otimes \Z_{(p)})$ be the ideals of endomorphisms that factor through an object of $\add(M)$,
or $\add(M\otimes  \Z_{(p)})$, respectively.

First, note that $I\otimes  \Z_{(p)}=I_p$. The inclusion $\subseteq$ is clear,
and if $f\in I_p$, then there exist a finite set $I$, and for each $i$ in $I$ the morphisms $u_i\colon N\to M$, $v_i\colon M\to N$
and integers $k_i$, $s_i$ coprime to $p$ such that $f = \sum_{i\in I} \frac{v_i}{s_i}\circ \frac{u_i}{k_i}$.
Thus, we can write $f$ as $\frac{1}{r}\sum_{i\in I} v_i'\circ u_i'$,
where $r$ is coprime to $p$ and $v_i'$, $u_i'$ are multiples of $v_i$, $u_i$, respectively. Thus, $f\in I\otimes  \Z_{(p)}$.

Second, note that $I$ equals $\End(N)$ if and only if $N\in \add(M)$, and, similarly,  $I_p$ equals $\End(N\otimes  \Z_{(p)})$
if and only if $N\otimes  \Z_{(p)} \in \add(M \otimes \Z_{(p)})$.
Thus, by assumption, for any prime $p$ we have $I_p=\End(N\otimes  \Z_{(p)})$,
and by the previous observation $I\otimes  \Z_{(p)} = \End(N)\otimes \Z_{(p)}$.
Thus, $I=\End(N)$ and $N\in\add(M)$.
\end{proof}

The most important advantage of $\CMnum$ compared to $\CM$ is a well-understood local-to-global behavior.

\begin{theorem}[Drozd--Roiter Theorem, {\cite[Theorem 2.6]{Drozd}}]\label{thm:drozd}
The following results hold for integral numerical motives.
\begin{renumerate} 
\item If $M \loc N$, then $N$ is a direct summand in $M \oplus M$. 
to $M$.
\item (Roiter addition theorem) Given $M, N, K$ such that $M  \loc N$ and $M_\QQ$ is a direct summand in $K_\QQ^{\oplus \ell}$ for some $\ell$,
there exists $K' \loc K$ such that $M \oplus K \simeq N \oplus K'$.
\end{renumerate}
\end{theorem}

\begin{proof}
Let us first prove (ii).    
Set $\Lambda = \End(M \oplus K)$. Since $\CMnum$ is idempotent complete, we have
an equivalence
\[\begin{aligned}
\Psi(-) \colon \add(M \oplus K) &\to \proj{\Lambda}\\
Q &\mapsto \Hom(M \oplus K, Q)\\
\end{aligned}\]
where $\proj{\Lambda}$ is a category of finitely generated projective right $\Lambda$-modules, see e.g.\ \cite[Proposition 2.3]{Krause} or \cite[Lm.~1.1]{Drozd}.
Since $N \in \add(M)$ by Lemma~\ref{lm:local_lies_add}, and thus $M, N, K \in \add(M \oplus K)$, to prove (ii) we can work in the category $\proj{\Lambda}$.

Note that 
$Z = \Psi(K)$ is a faithful $\Lambda$-module,
which means that only $0 \in \Lambda$ annihilates $Z$. 
Indeed, let $\gl \in \Lambda$ such that $z \circ \gl = 0$ 
for all $z \in Z$.
By assumption, we have a factorization of the identity map
$$M_\QQ \oplus K_\QQ \xto{v} K_\QQ^{\oplus \ell + 1} \to M_\QQ \oplus K_\QQ,$$
and $v \circ \gl_\QQ = 0$, {since a multiple of each of component of $v$ lies in $Z$}. Hence $\gl_\QQ = 0$,
which implies that $\gl = 0$ because
$\Lambda$ is torsion-free.
As $\Lambda$, $\Psi(M)$ and $\Psi(N)$ are finitely generated 
free $\ZZ$-modules 
(that is $\Lambda$-\textsl{lattices} in the terminology of \cite[(23.4)]{CurtisReiner}), 
and since $\Psi(M), \Psi(N)$ have the same genus as $\Lambda$-modules,
 by the classical Roiter addition theorem 
(see \cite[Theorem 31.28]{CurtisReiner} or~\cite[Corollary 6.4]{Guralnick})
there exists a $\Lambda$-module $Z'$ such that
\[
\Psi(M) \oplus Z \simeq
\Psi(N) \oplus Z'.
\]
Since $Z'$ is clearly projective,
we can write $Z' \simeq \Psi(K')$ for some $K' \in \add(M \oplus K)$. 
It follows from Corollary~\ref{cr:num_local_cancelllation} that $K' \loc K$.

The claim (i) now follows by applying (ii) with $K = M$. 
\end{proof}

\begin{example}\label{ex:tate_genus} 
If follows from Theorem \ref{thm:drozd}(i) that if $M$ is a Tate motive and $N \loc M$, then $N \simeq M$. Indeed, $N$ is a direct summand of $M \oplus M$, hence it is also a Tate motive, and its type can be read off from any localisation.
\end{example}

The Roiter--Drozd Theorem can be effectively applied to  motives that are rationally Tate
(see Section~\ref{sec:tate_phv} for examples of such motives) as follows.
For a numerical motive $M$,
let its \emph{reduced Tate type}
 be the direct sum of all motives $\Z(i)$, without multiplicities,
that appear as summands in $\Tate(M)$.

\begin{corollary}\label{cr:tate_equiv_rationally_tate}
    Let $M, N\in \CMnum$ be motives
    such that $M\otimes\QQ \simeq N\otimes\QQ$ is a Tate motive in $\CMnum[\kk, \QQ]$.
    Let $T$ be the
    {reduced Tate type} of $M$. 

    Then the following are equivalent:
    \begin{enumerate}
        \item $M\loc N$;
        \item $M\oplus T\simeq N\oplus T$;
        \item $M\sim_{\cT} N$.
    \end{enumerate}
\end{corollary}
\begin{proof}
    (1)$\implies$(2): By Theorem~\ref{thm:drozd}~(ii) with $K=T$ we get $M\oplus T\simeq N\oplus T'$ where $T\loc T'$.
    By Example~\ref{ex:tate_genus} we have $T'\simeq T$.
     (2)$\implies$(3) follows by definition.
    Using Corollary~\ref{cr:num_local_cancelllation} and $\Tate(M)=\Tate(N)$ we deduce (3)$\implies$(1).
\end{proof}

Finally we recall 
the concept of the genus of a numerical motive, adapting the general construction of Drozd~\cite[Def.~2.1]{Drozd}.

\begin{definition}\label{def:genus}
    Let $M\in \CMnum$.
    The set of isomorphism classes of objects locally isomorphic to $M$ is called the \textsl{genus} of $M$:
    \[
        \rG(M) := \left\{\,  N\in\CMnum \;|\; N\loc M \,\right\}/\simeq.
    \]
\end{definition}

The genus $\rG(M)$ is a finite set, see e.g. \cite[Theorem 2.11]{Drozd} or \cite[Proposition 2.6, Theorem 2.7]{Efimov-Leq}.
A certain quotient of $\rG(M)$ admits a structure
of an abelian group 
called the class group of $M$ \cite[Cr.~2.7]{Drozd}.
We restrict the exposition to the case when $\End(M)$ is a commutative.
This applies for example when $M=\M_{\num}(\SB_A)$ is the numerical motive of a Severi--Brauer variety.

\begin{proposition}\label{prop:genus_commutative_ring}
    Let $M\in \CMnum$ be such that $\End(M)$ is a commutative ring.
    For every $N, N' \in \rG(M)$ there exists a unique
    $N'' \in \rG(M)$ such that $N \oplus N' \simeq N'' \oplus M$. The operation $[N] + [N'] = [N'']$ 
    makes $\rG(M)$ into an abelian group with $[M]$ as a zero element.
    Furthermore we have an isomorphism 
    \[\rG(M) \simeq \Pic(\End(M))
    \]
    mapping $N$ to $\Hom(M,N)$.
\end{proposition}

This is a standard result;
we provide a proof for the convenience of the reader.

\begin{proof}
    Let $R = \End(M)$. Since $R$ is a finitely generated $\ZZ$-module, it is
    a (commutative) Noetherian ring of Krull dimension one.
 
    By Lemma~\ref{lm:local_lies_add} every $N\in\rG(M)$ lies in $\add(M)$.
    The latter category is equivalent to the category $\proj{R}$ of finitely generated projective $R$-modules (see e.g.\ \cite[Proposition 2.3]{Krause} or \cite[Lm.~1.1]{Drozd}).
    Thus $\rG(M)$ is in a natural bijection with the set of isomorphism classes of projective $R$-modules
    that are free of rank one after localization at every prime $p$. 

    However, $R_{(p)}$ is semilocal (its maximal ideals
    are in one-to-one correspondence with the maximal ideals of $R/pR$, which is a finite ring), and hence $\Pic(R_{(p)})=0$.
    Thus, every line bundle over $R$ is trivial after localization at each prime $p$,
    and $\rG(M)$ is isomorphic as a set to $\Pic(R)$.

    Given rank one projective $R$-modules $N, N'$, existence of $N''$ follows from the classical Serre
    cancellation theorem \cite[Theorem 1]{serre-cancellation}
    but also from the Roiter--Drozd 
    Theorem \ref{thm:drozd}.
    Uniqueness of $N''$ follows by considering the determinant of a projective module which implies that $N'' \simeq N \otimes N'$. The same argument shows that $\rG(M) \simeq \Pic(R)$ as a group.
\end{proof}

\begin{example}
Take $\kk = \CC$ and
let $E$ be the elliptic curve $\CC/\ZZ[\sqrt{-5}]$. Then
$$\End(\rM_\num(E)) = \ZZ \times \ZZ[\sqrt{-5}] \times \ZZ,$$
so $G(\rM_\num(E)) \simeq \Pic(\ZZ[\sqrt{-5}]) \simeq \ZZ/2$.

The nontrivial element of $G(\rM_\num(E))$
corresponds to the motive of 
another elliptic curve $E' \cnec \CC/ I$
where $I= (2, 1 + \sqrt{-5})$, which is an ideal
representing the non-trivial element of $\Pic(\ZZ[\sqrt{-5}])$.
One can show that $\rM_{\num}(E)\otimes \ZZ_{(p)} \simeq \rM_{\num}(E')\otimes \ZZ_{(p)}$
for any prime number $p$ by exhibiting for each $p$, 
an isogeny whose degree is not divisible by $p$.
For odd $p$, we can take
the isogeny $E' \to E$ induced by the identity on $\CC$.
For $p=2$, 
we take the isogeny $E \to E'$ defined by multiplication by
$1 + \sqrt{-5}$. 
Hence $\rM_{\num}(E') \in G(\rM_{\num}(E))$.

Note that by Example \ref{ex:curves-k-bar}
(or by Theorem~\ref{thm:ell-torsors}) the motives $\rM(E)$ and $\rM(E')$ are not Tate
stably equivalent. One can show that $\rM_{\num}(E)$ and $\rM_{\num}(E')$ are not Tate
stably equivalent as well,
therefore
for integral numerical motives,
$M \loc N$ need not imply $M\sim_{\cT} N$.
\end{example}

\subsection{Numerical motives of projective homogeneous varieties}

Let $\kk$ be a field and let $R$ be a commutative ring.

\begin{definition}
Let $\cP(\kk, R) \subset \CM[\kk, R]$, $\cP_{\sp}(\kk, R) \subset \CMsp[\kk, R]$ and $\cP_{\num}(\kk, R) \subset \CMnum[\kk, R]$ 
be the subcategories additively generated by direct summands of motives of  projective homogeneous varieties for semisimple algebraic groups. 
\end{definition}

When $R = \ZZ$ and if the ground field $\kk$ is clear from the context, we write $\cP = \cP(\kk, \ZZ)$, and similarly for
$\cP_\sp$, $\cP_\num$.

\begin{theorem}\label{th:phv_semiprime_num}
{Let $R$ be flat over $\ZZ$.}
Then there is a canonical equivalence of the categories 
$\cP_{\sp}(\kk, R) \simeq \cP_{\num}(\kk, R)$
and the morphisms in this category are given as the image of the scalar extension 
\begin{equation}\label{eq:cP-num-Homs}
\Hom_{\cP_{\num}(\kk, R)}(M, N) = \Ima\left(\Hom_{\CM(\kk, R)}(M, N) \to \Hom_{\CM(\ol{\kk}, R)}(\ol{M}, \ol{N})\right).    
\end{equation}
\end{theorem}

    The groups \eqref{eq:cP-num-Homs} are a part of the standard toolbox in the study of such motives, see e.g.\ \cite[Sec.~72]{ElmanKarpenkoMerkurjev2008}, \cite[Rk.~2.7]{Karpenko2013UpperMotives}.
The proof of this theorem follows from the next lemma and Rost nilpotence, as explained below.

\begin{lemma}\label{lm:num_geom_tate_motives}
    Let $M, N \in \CM[\kk, R]$ 
    such that $\ol{M}:=M_{\ol{\kk}}$, $\ol{N}:=N_{\ol{\kk}}$ are Tate motives.
    Then the group $\Hom(M_{\num}, N_{\num})$ is naturally isomorphic to the image of the map $\Hom(M, N)\to \Hom(\ol{M}, \ol{N})$, denoted by $\ol{\Hom}(M,N)$.
\end{lemma}
\begin{proof}
    For any Chow motives $M, N$ 
    we have the following commutative diagram:
    \begin{center}
        \begin{tikzcd}
            \Hom(M,N) \arrow[r, twoheadrightarrow] & \ol{\Hom}(M,N) \arrow[r, hookrightarrow] \arrow[d, twoheadrightarrow] & \Hom(\ol{M}, \ol{N}) \arrow[d] \\
                         & \Hom(M_{\num}, N_{\num}) \arrow[r, hookrightarrow] & \Hom(\ol{M}_{\num}, \ol{N}_{\num})
        \end{tikzcd}
    \end{center}
   The construction of the left vertical arrow in the diagram uses that an 
   element 
   that vanishes over $\ol{\kk}$ 
   is numerically trivial, because the degree of a $0$-cycle is stable 
    under the base change. {The injectivity of the horizontal arrows is clear for $R=\ZZ$, and follows in general by flatness of $R$.}
    
    Since $\ol{M}$, $\ol{N}$ are Tate motives,
    the right vertical arrow is an isomorphism.
    The claim now follows from the diagram chase.
\end{proof}

\begin{proof}[Proof of Theorem~\ref{th:phv_semiprime_num}]
Note that for a projective homogeneous variety $X$ over $\kk$, the motive $\M({X}_{\ol{\kk}})$ is Tate
by a result of Köck~\cite{Koeck1991} (see also \cite [Cr.~66.4]{ElmanKarpenkoMerkurjev2008} and note that ${X}_{\ol{\kk}}$ is cellular by the Bruhat decomposition).
The claim about morphisms now follows from Lemma~\ref{lm:num_geom_tate_motives}.

By Proposition~\ref{prop:Msp_to_Mnum} there is a full functor 
$$\cP(\kk, R)  /  \Nil(\cP(\kk, R))
=\cP_{\sp}(\kk, R)\to \cP_{\num}(\kk, R),$$
and it remains to check that it is also faithful. 
Indeed, the functor will be then an equivalence, since $\cP_{\sp}(\kk, R)$ is idempotent-complete by Lemma~\ref{lm:sp_lift}.

Recall that the ideal $\Nil(\cP(\kk, R))$ is determined by its values on endomorphisms of all objects, see Proposition \ref{pro-stvslownil}. 
Let $M\in\cP(\kk, R)$,
we claim that the kernel of $\End(M)\to \End(M_{\num})=\ol{\End}(M)$ lies in the nilradical of $\End(M)$.
It was shown in~\cite[Th.~8.2]{ChernousovGilleMerkurjev2005} that every element in this kernel is nilpotent (Rost nilpotence),
and it is explained in \cite[Sec.~4.1]{GilleToAppear} that the same proof actually shows that 
the kernel is a nilpotent ideal and works with any coefficient ring $R$.
It now follows from Proposition~\ref{prop:app-nil-ideals} that this nilpotent ideal lies in the kernel of the map to 
$\End(M_{\sp})$.
Therefore we have $\End(M_{\num})=\End(M)/\Nil_*(\End(M))$, which finishes the proof.
\end{proof}

We will mainly use the following corollary of Theorem~\ref{th:phv_semiprime_num}.

\begin{corollary}\label{cr:phv_from_num_to_chow}
    Let $M,N$ be the motives in $\cP$. 
    \begin{enumerate}
        \item     If $M_{\num}$ is a direct summand of $N_{\num}$,     then $M$ is a direct summand of $N$.
        \item     If $M_\num\simeq N_\num$, then $M\simeq N$.
        \item     For a prime $p$, if $M_{\num}\otimes \Zp\simeq N_{\num}\otimes \Zp$, then $M\otimes\Zp\simeq N\otimes\Zp$.
    \end{enumerate}
\end{corollary}
\begin{proof} Since $\cP_{\sp}\simeq \cP_{\num}$ with integral or $\Zp$-coefficients by Theorem~\ref{th:phv_semiprime_num},
the claims follow from Lemma~\ref{lm:sp_lift}.
\end{proof}

\subsection{Tate-stable equivalence of projective homogeneous varieties}\label{sec:tate_phv}

Let $\cP^{o}\subset \CM$ be the additive closure of the direct summands of 
the motives of projective homogeneous varieties over $\kk$ that rationally are Tate motives.
Note that $\cP^o$ is closed under the tensor product of motives.
We have the following characterization of objects in $\cP^o$.

\begin{lemma}\label{lm:P0-characterization}
An object $M \in \cP$
belongs to
$\cP^o$
if and only 
if the Galois action on
$\CH^*({M}_{\kk^\sep})$ is trivial.
\end{lemma}

\begin{proof}
If $M \in \cP^o$, then the Galois action on $\CH^*(M_{\kk^\sep})_\QQ$ is trivial,
hence it is also trivial on $\CH^*(M_{\kk^\sep})$.

Conversely, for any $M\in \cP^0$, there exists a Galois field extension $K/\kk$ such that
$M_K$ is rationally a Tate motive.
For any Galois extension $K/k$, the maps $\End(M \otimes \QQ) \to \End({M}_K \otimes \QQ)^{\Gal(K/\kk)}$
and $\CH^*(M)\otimes \QQ\to \CH^*(M_K)^{\Gal(K/\kk)}\otimes \QQ$ are isomorphisms.
By assumption the Galois action is trivial for $K$ such that $M_K\otimes \QQ$ is Tate, and therefore
the decomposition of the identity morphism of $\End(M_K \otimes \QQ)$ 
into a sum of decomposable elements descends to $\kk$. 
Hence $M \otimes \QQ$ is a Tate motive. 
\end{proof}

For the purposes of this article, the main examples of projective homogeneous spaces whose motives
are in $\cP^{o}$ 
are Severi--Brauer varieties and their products.
Other examples can be constructed using Lemma~\ref{lm:P0-characterization}. Indeed, if $X$ is homogeneous for the semisimple algebraic group $G$, 
then  $\M(X)\otimes \QQ$ is a Tate motive, if $G$ is an \textit{inner form} (see e.g.\ \cite[Sec.~2.3]{Tits1971Classification}),
i.e.\ if the ${}^*$-action on the Dynkin diagram of $G$ is trivial,
or if $G$ is of \textit{inner type} in the sense of \cite[Def.~1.11]{PetrovSemenovZainoulline2008}, see [loc.cit., Lm.~1.12].
In particular, semisimple algebraic groups of the type $C_n$ or of one of the exceptional types $G_2, F_4, E_7, E_8$
are of inner type. Among other examples are orthogonal (isotropic) Grassmannians for quadratic forms with trivial discriminant.

\begin{theorem}\label{th:tate_phv_inner}
    Let $M, N\in \cP^{o}$. Then the following are equivalent:
    \begin{enumerate}
        \item $M_{\num}\loc N_{\num}$;
        \item $M\otimes \Fp\simeq N\otimes \Fp$ for all primes $p$;
        \item $M\sim_{\cT} N$ and $\Tate(M)\simeq \Tate(N)$.
    \end{enumerate}
    Moreover, if these conditions hold,
    then 
    \begin{enumerate}[label=(\roman*)]
        \item $M$ is a direct summand of $N\oplus N$;
        \item $M\oplus T\simeq N\oplus T$, where $T$ is the reduced Tate type of $M$. 
        \end{enumerate}
\end{theorem}
\begin{proof}
    (2)$\implies$(1) follows from Proposition~\ref{prop:local_finite_coeff}.
    (1)$\implies$(2): it follows from Corollary~\ref{cr:phv_from_num_to_chow}
    that $M\otimes\Zp\simeq N\otimes\Zp$, hence also $M\otimes \Fp\simeq N\otimes \Fp$.
    The other implications between (1), (2), (3) follow directly from Corollary~\ref{cr:tate_equiv_rationally_tate}.

    To get (i), note that the corresponding claim for $M_\num$, $N_\num$
    follows from Theorem~\ref{thm:drozd}~(i). The claim~(ii) for $M_\num$,
    $N_\num$ is Corollary~\ref{cr:tate_equiv_rationally_tate}.    
    Passing from numerical to Chow motives is achieved by 
    Corollary~\ref{cr:phv_from_num_to_chow}.
\end{proof}

    Note that the Tate-stable equivalence~(ii) has multiplicities of Tate summands in $T$ at most one,
    which is a stronger statement than one obtains in general by Theorem~\ref{thm:Tate-main}.

\begin{remark}
    One can also apply Theorem~\ref{thm:drozd} for a similar study of the whole category $\cP$.
    For $M\in \cP$, the motive $M\otimes \QQ$ is not necessarily Tate, but Artin--Tate,
    i.e. a direct sum of the Tate twists of the motives of finite separable extensions of the base field.
    The local isomorphism of such motives
    implies their equivalence up to Artin-Tate motives.
\end{remark}

\subsection{Amitsur equivalence of Severi--Brauer varieties}

We illustrate Theorem~\ref{th:tate_phv_inner} with an example of Severi--Brauer varieties.
We rely on the following foundational result by Karpenko.

\begin{theorem}[Karpenko]\label{th:SB_upper}
Let $A$, $B$ be central simple algebras over $\kk$ of the same degree.
\begin{enumerate}
    \item Then $\M(\SB_A)\simeq\M(\SB_B)$ if and only if 
     $[A]=\pm [B]$ in $\Br(\kk)$;
     \item  For a prime number $p$, $\rM(\SB_A) \otimes \FF_p \simeq \rM(\SB_B) \otimes \FF_p$  
    if and only if $p$-primary components of $[A], [B]$ generate the same subgroup of $\Br(\kk)[p^\infty]$.     
\end{enumerate}
\end{theorem}
\begin{proof}
    (1) is \cite[Criterion~7.1]{Karpenko2000Criteria}.
    (2) 
    If $K/\kk$ is a finite field extension of degree coprime to $p$,
    then the functor $\cP^0_{num}(\kk, \FF_p)\to \cP^0_{num}(K, \FF_p)$ is fully faithful 
    and $\Br(\kk)[p^\infty]\to \Br(\kk)[p^\infty]$ is injective.
    Hence we can assume
    that $A$ and $B$ are central simple algebras of 
    $p$-primary index.
    If $A$ is Brauer-equivalent to a division algebra $D_A$, 
    then the motive $\rM(\SB_A) \otimes \FF_p$ decomposes as $\oplus_{i\in I} \M(\SB_{D_A})(i)$ by~\cite[Th.~1.3.1]{Karpenko1996SeveriBrauer} for some set $I$.
    Moreover, since $D_A$ has $p$-primary degree,
    by~\cite[Cr.~2.22]{Karpenko2013UpperMotives} $\M(\SB_{D_A})$ is indecomposable, and therefore is isomorphic
    to the upper motive $U_A$ of $\SB_A$.
    Similarly,  $\M(\SB_B)\otimes \FF_p$ decomposes as  $\oplus_{i\in I} U_B(i)$ for the same set $I$,
    where $U_B$ is the upper motive of $\SB_B$.
    By the uniqueness of the upper motives~\cite[Remark~2.13]{Karpenko2013UpperMotives},
    we have $\rM(\SB_A) \otimes \FF_p \simeq \rM(\SB_B) \otimes \FF_p$ 
    if and only if
    the upper motives $U_A$, $U_B$ are isomorphic.
    The latter is equivalent to both 
    $(\SB_A)_{\kk(\SB_B)}$ and $(\SB_B)_{\kk(\SB_A)}$ having $0$-cycles of degree coprime to $p$~\cite[Cr.~2.15]{Karpenko2013UpperMotives}.
    This is precisely the property that $[A]$ and $[B]$ generate the same subgroup of $\Br(\kk)[p^\infty]$. 
\end{proof}

\begin{corollary}\label{cr:mot_sb_local}
    Let $p$ be a prime number.
    Then $\M_{\num}(\SB_A) \otimes \ZZ_{(p)}\simeq 
    \M_{\num}(\SB_B) \otimes \ZZ_{(p)}$
    if and only if $p$-primary components of $[A], [B]$ generate the same subgroup of $\Br(\kk)[p^\infty]$.
\end{corollary}
\begin{proof}
    Follows from the theorem and Proposition~\ref{prop:local_finite_coeff}.
\end{proof}

\begin{definition}
We say that two central simple algebras $A$ and $B$ over a field $\kk$ are \textsl{Amitsur equivalent} if they have the same degree and their classes generate the same cyclic subgroup in $\Br(\kk)$. In this case we also say that
the corresponding Severi--Brauer varieties $\SB_A$ and $\SB_B$ are Amitsur equivalent.
\end{definition}

\begin{theorem}\label{th:SB_amitsur_tate}
    Let $A, B$ be central simple algebras over $\kk$ of the same degree $d+1$.
    Then the following are equivalent:
    \begin{enumerate}
        \item\label{it:amitsur} $\SB_A$ and $\SB_B$ are Amitsur equivalent;
        \item\label{it:local} $\M_{\num}(\SB_A)\loc \M_\num(\SB_B)$;
        \item\label{it:tate} $\M(\SB_A)$ and $\M(\SB_B)$ are Tate-stably equivalent;
        \item\label{it:tate_explicit} $\M(\SB_A)\oplus \bigoplus_{i=0}^d \Z(i) \simeq \M(\SB_B)\oplus \bigoplus_{i=0}^d \Z(i)$;
        \item\label{it:K0-equal} $\M(\SB_A)\oplus N \simeq \M(\SB_B) \oplus N$ for some $N\in \CM$ (i.e.\ $[\M(\SB_A)]=[\M(\SB_B)]$ in $\rK_0(\CM)$).
    \end{enumerate}
\end{theorem}
\begin{proof}
   The equivalence (\ref{it:amitsur})$\Longleftrightarrow$(\ref{it:local}) 
    follows from Corollary~\ref{cr:mot_sb_local}.
    
The equivalence (\ref{it:tate})$\Longleftrightarrow$(\ref{it:tate_explicit}) follows from Theorem~\ref{thm:Tate-main}.
  
    (\ref{it:K0-equal})$\implies$(\ref{it:local}) follows from Corollary~\ref{cr:num_local_cancelllation}.
    
    (\ref{it:local})$\implies$(\ref{it:tate_explicit}) holds by Theorem~\ref{th:tate_phv_inner}.

     (\ref{it:tate_explicit})$\implies$(\ref{it:K0-equal}) is trivial.
\end{proof}

\begin{remark}
    It follows from Karpenko's Theorem~\ref{th:SB_upper}~(1)
    that the Tate motive $\oplus_{i=0}^d \Z(i)$ in the isomorphism of Theorem~\ref{th:SB_amitsur_tate}~(\ref{it:tate_explicit}) cannot be canceled out.
\end{remark}

Here is another example of Tate-stable equivalence of Severi--Brauer varieties,
in which the Tate types of the corresponding motives have multiplicities higher than $1$,
and so the explicit Tate-stable equivalence obtained via~Theorem~\ref{th:tate_phv_inner} is stronger than the general version of Theorem~\ref{thm:Tate-main}.

\begin{proposition}
    Let $B,C$ be central simple algebras over $\kk$ of coprime indices $n$ and $m$ respectively and $r$ a positive integer coprime to $n$. Let
     $B^{(r)}$ be the central simple algebra of the same degree as $B$ and representing the Brauer
    class
     $r[B] \in \Br(\kk)$
    and $A:=B^{(r)}\otimes C$; $A$ is a 
    central simple algebra of index $n\cdot m$.
    Then there is an isomorphism of Chow motives
    \[
     \bigoplus_{i=0}^{m-1} \M(\SB_A)(i) \oplus \bigoplus_{j=0}^{nm+m-2} \Z(j) \simeq \bigoplus_{i=0}^{n-1} \M(\SB_B)\otimes\M(\SB_C) (i\cdot m)\oplus \bigoplus_{j=0}^{nm+m-2} \Z(j).
    \]
\end{proposition}
Note that when $C \simeq \kk$ is a trivial algebra, we obtain the Tate-stable equivalence
    from Theorem \ref{th:SB_amitsur_tate}.

\begin{proof}
    It is easy to see that the two motives we are comparing have the same Tate type. Thus
    by Theorem~\ref{th:tate_phv_inner} it suffices to check that for every prime $p$ there is an isomorphism
    \[
    \bigoplus_{i=0}^{m-1} \M(\SB_A)(i)\otimes\Fp \simeq
    \bigoplus_{i=0}^{n-1} \
    \M(\SB_B)\otimes\M(\SB_C)(i\cdot m)\otimes\Fp
    \]
    If $p$ is coprime to $n$ (resp., coprime to $m$) then 
    $\M(\SB_B)\otimes \FF_p$ is Tate
    (resp. $\M(\SB_C)\otimes \FF_p$
    is Tate) and
    we are reduced to comparing the motives of Severi--Brauer varieties. The claim now follows as in the proof of Theorem~\ref{th:SB_upper}.
\end{proof}

\subsection{Genus of Severi--Brauer varieties}

The goal of this section is to establish the following theorem that describes the relations 
between direct sums of the motives of Amitsur equivalent Severi--Brauer motives.

\begin{theorem}\label{th:genus_SB}
    Let $A, B,C, D$ be Amitsur equivalent central simple algebras over $\kk$
    so that
    $[B]=r[A]$, $[C]=s[A]$ 
    with $r,s\in\ZZ$ coprime to the order of $[A]$.
    Then the following isomorphism holds 
    \begin{equation}\label{eq:sb_genus}
        \M(\SB_B)\oplus \M(\SB_C)\simeq \M(\SB_A)\oplus \M(\SB_D),
    \end{equation}
    if and only if $[D]=\pm rs [A]$ in $\Br(\kk)$. 
\end{theorem}
\begin{remark}
    As follows from the proof, the relations (\ref{eq:sb_genus})
    are the generators of all relations between finite direct sums of $\M(\SB_E)$, where $E$ is Amitsur equivalent to $A$.
\end{remark}

\begin{proof}
    Let $E$ be a central simple algebra over $\kk$ that is Amitsur equivalent to $A$,
    i.e.\ $[E]=e[A]$ in $\Br(\kk)$ where $e$ is coprime to the order of $[A]$, and $E$ has the same degree as $A$.
    Let 
    \[
    L_e=\Hom(\M_{\num}(\SB_A), \M_{\num}(\SB_E))
    \]
    considered as a module over the ring $R_A=\End(\M_{\num}(\SB_A))$.
    By Proposition~\ref{prop:genus_commutative_ring},
    it is an invertible $R_A$-module, and 
    to prove  the theorem it suffices
    to show that $L_r\otimes_{R_A} L_s\simeq L_{rs}$ for all $r,s$ (note that $L_r\simeq L_{-r}$ as follows from Karpenko's Theorem~\ref{th:SB_upper}(1)).
    This is achieved, after some preliminary work, in Lemma~\ref{lm:SB_tensor_product} below.
\end{proof}

    We start by recalling some elementary results about Chow groups of Severi--Brauer varieties.
    For any central simple algebra $A$ 
    of degree $d + 1$
    we can consider
    the image
    \begin{equation}\label{eq:xk-defined}
    \overline{\CH}^k(\SB_A) := 
    \Ima\left(\CH^k(\SB_A) \to \CH^k(\P^d_{\ol{\kk}})\right) =
    \ZZ\cdot x_k h^k_A \subset \CH^k(\P^d_{\ol{\kk}})=\ZZ\cdot h^k_A.
    \end{equation}
    The  positive integer constants $x_k$, $0 \le k \le d$,  are important invariants of $A$ which are in general hard to compute.
    We always have
    \begin{equation}\label{eq:x_k-div-d+1}
    x_k \;|\; d+1
    \end{equation}
    because $(d+1)h^k \in \overline{\CH}^k(\SB_A)$ can be obtained as the image of $p_* (h^k)$ for $p\colon X_L \to X$ where $L/\kk$ is a degree $d+1$ splitting field of $A$.
    
    \begin{example}\label{ex:x_k-SBA-p}
    If $A$ is a division algebra of degree $p$, then by \cite[Cr.~4]{Karpenko1995TopologicalFiltration} we have
    \[
    x_k = \begin{cases}
        1, & k = 0 \\
        p, & 0 < k \le p-1 \\
    \end{cases}
    \]
    \end{example}

By \eqref{eq:cP-num-Homs} in Theorem \ref{th:phv_semiprime_num} the next result computes the group of morphisms between numerical motives of Severi--Brauer varieties.

\begin{lemma}\label{lm:CH-product-SB}
    Let $A, B$ be central simple algebras over $\kk$ of the same degree $d+1$ and $[B]=r[A]$ in $\Br(\kk)$ for some $r\in \ZZ$.
    Then $\overline{\CH}^d(\SB_A \times \SB_B) \subset \CH^d(\P^d_{\ol{\kk}} \times \P^d_{\ol{\kk}}) = \ZZ\langle h_A^d, h_A^{d-1} h_B, \dots, h_B^d\rangle$
    is additively generated by the following elements:
    \[
        x_k h_A^k (r\cdot h_A -h_B)^{d-k}, \quad 0\le k \le d
    \]
    where $x_k$ are determined by \eqref{eq:xk-defined}.
\end{lemma}
\begin{proof}
    By assumption, $B$ splits over any field extension which splits $A$. 
    Hence $\SB_B$ splits over 
    any point of $\SB_A$.
    It follows that $\SB_A \times \SB_B \xto{\pr_1} \SB_A$ is a projective bundle $\P_{\SB_A}(\cV)\to \SB_A$ 
    for a vector bundle $\cV$ on $\SB_A$. 
    
    Therefore there exists a line bundle
    $\cL$, {the relative $\cO(-1)$ for $\P_{\SB_A}(\cV)$,}
    on $\SB_A \times \SB_B$ which becomes $\cO(t, -1)$ after scalar extension to the algebraic closure.
    We have an exact sequence
    \[
        0 \to \Pic(\SB_A \times \SB_B) \to \Pic(\P^d_{\ol{\kk}} \times \P^d_{\ol{\kk}}) \to \Br(\kk),
    \]
    where the last map sends $h_A$ to $[A]$ and $h_B$ to $[B]$.
    It follows that
    $t$ is congruent to $r$ modulo the period of $A$. 
    Furthermore,  twisting by a line bundle pulled back from $\SB_A$ we 
    can assume $t = r$. 
    
    By the projective bundle formula we can now compute  
    \begin{equation}\label{eq:PB_for_SB_A_SB_B}
        \ol{\CH}^d(\SB_A\times \SB_B) \simeq 
        \bigoplus_{k = 0}^d
        \ol{\CH}^k(\SB_A) \cdot 
        c_1(\cL)^{d-k}
    \end{equation}
    and the claim follows.
\end{proof}

We now consider the $r = 1$ case in more detail.
Consider the ring 
\[
\ZZ^{d+1} = \bigoplus_{i=0}^d \Z \cdot h_1^i h_2^{d-i} = \CH^{d}(\P^d \times \P^d),
\]
that is, the multiplication is given by $h_1^ih_2^{d-i} \cdot h_1^jh_2^{d-j}=\delta_{ij} h_1^ih_2^{d-i}$.
Define the elements
\[
    v_k := x_k\cdot h_1^k(h_1-h_2)^{d-k}, \quad 0\le k\le d
\]
and set $R_A$ be the subgroup of $\Z^{d+1}$ generated by these elements.
By \eqref{eq:cP-num-Homs} and
Lemma \ref{lm:CH-product-SB}, $R_A$ is a ring and we have a ring isomorphism
\[
R_A \simeq \End(\rM_{\num}(\SB_A)).
\]

\begin{example}\label{ex:End-SBA-prime}
    Let $A$ be a division algebra of index (and degree) $p$. 
    Using the computation of the constants $x_k$ in
    Example \ref{ex:x_k-SBA-p}
    we can show
    \[
    \End(\M_{\num}(\SB_A)) 
    = \ZZ \cdot (h_1 - h_2)^{p-1} + p \Z^{p} \subset \Z^{p}.
    \]
    We use the polynomial identity
    \[
    (x - y)^{p-1} \equiv \sum_{i=0}^{p-1} x^i y^{p-1-i} \pmod{p}.
    \]
    to deduce
    that $R_A$ as a subring of $\End(\M_\num(\P^{p-1}_{\ol{\kk}}))=\Z^p$ 
    consists  
    of tuples $(a_0, \dots, a_{p-1})$
    with $a_0 \equiv a_1 \equiv \dots \equiv a_{p-1} \bmod p$.
\end{example}

The element $v_k \in R_A$ has non-zero coefficient of $h_1^j h_2^{d-j}$ in the basis $\{h_1^ih_2^{d-i}\}_{i=0}^d$
    if and only if $j\ge k$. Using this one can check that
    \begin{equation}\label{eq:product_v_k_v_r}
    v_k\cdot v_m \in \sum_{s \ge \max(k,m)} \Z v_s.    
    \end{equation}

Let $r$ be an integer coprime to $d+1$; consider the central simple algebra $A^{(r)}$ defined by the properties $[A^{(r)}] = r[A] \in \Br(\kk)$ 
and $\dim(A^{(r)}) = \dim(A)$.
Set
\begin{equation}
L_r := [\Hom(\rM_{\num}(\SB_A), \rM_{\num}(\SB_{A^{(r)}}))] \in \Pic(R_A)   
\end{equation}
where we used the canonical isomorphism $\rG(\rM_{\num}(\SB_A)) \simeq \Pic(R_A)$ from Proposition \ref{prop:genus_commutative_ring}.

\begin{lemma}\label{lm:SB_tensor_product}
    Let $r, s\in\ZZ$ be coprime to $d+1$. Then 
    $
    L_r\otimes_{R_A} L_s \simeq L_{rs}.
    $
\end{lemma}

\begin{proof}
We first introduce some notation.
By \eqref{eq:cP-num-Homs} and
Lemma \ref{lm:CH-product-SB} 
the 
subgroup $L_r\subset \ZZ^{d+1}$ is generated by
elements
\[
     w_k^{(r)}:= x_k\cdot  h_1^k(r\cdot h_1-h_2)^{d-k}, \quad 0\le k\le d. 
\]
In this notation, $w_k^{(1)} = v_k$.
    For an integer $r\in\Z$ coprime to $d+1$ define elements
    \[
    U_r := \sum_{i=0}^{d} r^i h_1^i h_2^{d-i} \in \Z^{d+1}.
    \]
    It is easy to see that for all $0\le k\le d$ we have 
    \begin{equation}\label{eq:Urvk}
    U_r \cdot v_k = r^k w_k^{(r)}    
    \end{equation}
    and also
    \begin{equation}\label{eq:Urs}
    U_r \cdot U_s=U_{rs}.    
    \end{equation}
    Since $R_A$ is a ring, we can write $1 = \sum_{k=0}^d y_k v_k$ for some integers $y_k$ and therefore
    \begin{equation}\label{eq:LUrLr}
    U_r = U_r \cdot 1 = \sum_{k=0}^d y_k U_r v_k =   
    \sum_{k=0}^d y_k r^k w_k^{(r)} \in L_r.
    \end{equation}

    Now we explain how to compute $L_r \otimes_{R_A} L_s$.
    Consider the multiplication map $L_r\otimes L_s \to \Z^{d+1}$. 
    It suffices to show that the image of this map is precisely $L_{rs}$.
    Indeed, the map is $R_A$-linear, so we will get a surjective map $L_r\otimes_{R_A} L_s\to L_{rs}$
    of invertible $R_A$-modules which is automatically an isomorphism.

    First, we check that $L_r\cdot L_s \subseteq L_{rs}$ by multiplying the generators.
    Inside $\QQ^{d+1}$ we can write the following equalities, using \eqref{eq:Urvk}:
    \[
      \omega^{(r)}_k \cdot \omega^{(s)}_{m} = \frac{1}{r^k} \cdot U_r \cdot v_k \cdot \frac{1}{s^m} \cdot U_s\cdot v_m
      = \frac{1}{r^k s^m}\cdot U_{rs} \cdot v_k\cdot v_m.
    \]
    {Using~\eqref{eq:product_v_k_v_r},} $v_k\cdot v_m \in R_A$ is a $\ZZ$-linear combination of the elements $v_j$, $j\ge \max(k,m)$.
    Hence by applying $U_{rs}$ to it we get a linear combination of elements $r^js^j \omega_j^{(rs)}$, $j\ge \max(k,m)$,
    and divided by $r^k s^m$ we get an element of $L_{rs}$.

Note that it follows from \eqref{eq:x_k-div-d+1} 
that $\M_{\num}(\SB_A)\otimes\ZZ[\frac{1}{d+1}]$, $\M_{\num}(\SB_B)\otimes\ZZ[\frac{1}{d+1}]$ are Tate motives,
and the inclusions $R_A\subset \ZZ^{d+1}$, $L_r\subset \ZZ^{d+1}$ become isomorphisms after inverting $d+1$.

    Let us show that the 
    multiplication map $L_r\otimes_{R_A} L_s \to L_{rs}$ is surjective. We have a chain of equalities
    \[
    (rs)^k w_k^{(rs)} = U_{rs} v_k = U_r \cdot U_s v_k = 
    U_r \cdot s^k w_k^{(s)} \in L_r \cdot L_s
    \]
    where we have used \eqref{eq:Urvk}, \eqref{eq:Urs} and \eqref{eq:LUrLr}.

    This shows that the cokernel $\Coker(L_r \otimes_{R_A} L_s \to L_{rs})$ is $(rs)^d$-torsion.
    On the other hand, after inverting $d+1$, all embeddings $L_r \subset \Z^{d+1}$ as well all the morphisms $L_r \otimes_{R_A} L_s \to L_{rs}$ 
    become isomorphisms. Since $\gcd((rs)^d, d+1) = 1$, this implies that $L_r \otimes_{R_A} L_s \to L_{rs}$ is surjective.
    The proof is now finished.
\end{proof}

Theorem~\ref{th:genus_SB} identifies the subgroup of $\rG(\M_{\num}(\SB_A))$ given by the 
motives of Amitsur equivalent Severi--Brauer varieties. 
We now explain that in general $\rG(\M_{\num}(\SB_A))$ 
contains more motives in it.

If $M=\M_{\num}(\SB_A)$ for a Severi--Brauer variety $\SB_A$ of dimension $d$,
we set {as before}
\[
R_A:=\End(M)=\CH^{d}(\SB_A \times \SB_A) \subset \End(\ol{M})\simeq \CH^d(\P^{d} \times \P^{d}) = \ZZ^{d+1}.
\]
This ring was computed in Proposition \ref{lm:CH-product-SB}
(applied when $r = 1$)
in terms of the constants $x_k$ defined in \eqref{eq:xk-defined}.
In particular by \eqref{eq:x_k-div-d+1}, $R_A$ contains $(d+1)\Z^{d+1}$.
By Proposition \ref{prop:genus_commutative_ring}, we have
\begin{equation}\label{eq:classgroup-SBA}
\rG(\M_{\num}(\SB_A)) \simeq \Pic(R_A).
\end{equation}

\begin{theorem}\label{thm:SB-genus}
If $A$ is a central simple
algebra of  degree $d+1$, 
the group \eqref{eq:classgroup-SBA} fits into an exact sequence
\begin{equation}\label{eq:pic_order}
\left(R_A / (d+1) \Z^{d+1}\right)^\times \times \{ \pm 1\}^{d+1} \to \left(\Z^{d+1}/(d+1) \Z^{d+1}\right)^{\times} \to \Pic(R_A) \to 0.
\end{equation}
Furthermore, assume that 
$A$ is a division algebra of prime degree $p$.
If $p = 2$, then $\Pic(R_A)$ is trivial and if $p > 2$, then
\[
\Pic(R_A) \simeq \left(\ZZ/(\tfrac{p-1}{2})\ZZ\right)^{p-1}.
\]
In particular, for every $p > 3$, there
exists a motive $N \in \CM(\kk)$
that is locally isomorphic to $\rM(\SB_A)$ but not isomorphic to $\rM(\SB_B)$ for any algebra $B$.
\end{theorem}
\begin{remark}
    Note that by~Theorem~\ref{thm:drozd}~(1), every motive $M$ in $\rG(\M_{\num}(\SB_A))$
    is a direct summand of $\M_{\num}(\SB_A)\oplus \M_{\num}(\SB_A)$.
    By Corollary~\ref{cr:phv_from_num_to_chow} it can be lifted to a Chow motive that is a direct summand
    of $\M(\SB_A)\oplus \M(\SB_A)$.
\end{remark}
\begin{proof}
The ring $R_A$ is commutative and of finite index in $\ZZ^{d+1}$. 
We recall how to compute the Picard group of such a ring (see e.g.\,\cite[Ch.~I, Sec.~2,3]{Weibel2013}).
Let $I = (d+1)\ZZ^{d+1}$.
Consider the following pullback square of rings
\begin{center}
    \begin{tikzcd}
        R_A \arrow[r, hookrightarrow] \arrow[d]& \ZZ^{d+1} \arrow[d] \\
        R_A/I \arrow[r, hookrightarrow] & \ZZ^{d+1}/I
    \end{tikzcd}
\end{center}

By Milnor patching, there is a Mayer--Vietoris exact sequence for Picard groups that for this square looks as follows (\cite[Ch.~I, Th.~3.10]{Weibel2013}):
\[
1 \to R_A^\times \to (R_A/I)^\times \times (\ZZ^{d+1})^\times \to (\ZZ^{d+1}/I)^\times \to \Pic(R_A) \to \Pic(R_A/I)\oplus \Pic(\ZZ^{d+1}) \to \Pic(\ZZ^{d+1}/I).
\]
However, $\Pic(\Z) = 0$ and also 
$\Pic(R_A/I)=0$, since $R_A/I$ is a finite ring,
and we obtain \eqref{eq:pic_order}.

Assume now that $d + 1 = p$ is a prime.
    In this case the ring $R_A$ is computed in Example~\ref{ex:End-SBA-prime} and it has the form $p\ZZ^p+\ZZ\cdot 1\subset \ZZ^p$
    so that \eqref{eq:pic_order} gives
    \[
        \FF_p^\times \times \{\pm 1\}^p \to (\FF_p^\times)^p \to \Pic(R_A) \to 0.
    \]
    and the computation of $\Pic(R_A)$  follows.

    Since $\add(\M_{\num}(\SB_A))\subset \cP$,
    all numerical motives in it can be lifted (uniquely up to isomorphism) to Chow motives by Theorem~\ref{th:phv_semiprime_num}.
    In particular, every   $L\in \Pic(R)$ gives rise to a motive $N\in \CM$. If $N=\M(\SB_B)$ for some central simple algebra $B$ over $\kk$,
    then $B$ is Amitsur equivalent to $A$ by Theorem~\ref{th:SB_amitsur_tate}. However, for $p > 3$
    there are only $\frac{p-1}{2}$ isomorphism classes of such motives,
    which is strictly less than $\left(\frac{p-1}{2}\right)^{p-1}$.
\end{proof}

\appendix

\section{Picard functors of curves on the category of fields}
\label{app:Picard}

Let $X$ be a variety over $\kk$.
We consider the functor
$$\Pic_{X/\kk}\colon \Field/\kk 
  \to \Ab \quad \quad L/\kk \mapsto \Pic(X_L)$$
from the category of field extensions over $\kk$ to
the category of abelian groups.
One can also consider  the relative Picard functor of $X$
sending a $\kk$-scheme $T$ to $\Pic(X \times_\kk T)/\pr_2^*\Pic(T)$,
and $\Pic_{X/\kk}$ is the restriction of this functor to fields.
The sheafification of the relative Picard functor in the \'etale topology is
denoted by $\ul{\Pic}(X)$, in particular, $\Picf(X)(L)=\Pic(X_{\overline{L}})^{\Gal(L)}$ for any field extension $L/\kk$.
If $X$ is proper, $\Pic(X_L)\to \Pic(X_E)$ is injective for any field extension $E/L/\kk$,
and therefore $\Pic_{X/\kk}$ is a subfunctor of the restriction of $\Picf(X)$ to the category $\Field/\kk$.

When $X$ is geometrically integral,
the functor $\ul{\Pic}(X)$ is representable 
by a group scheme~\cite[Theorem 9.4.8]{Kleiman2005}. 
If, moreover, $X$ is a smooth curve, 
then $\ul{\Pic}(X)$ is smooth~\cite[Proposition 9.5.19]{Kleiman2005}.

\begin{proposition}\label{pro-PictoPicf}
    Let $C$ and $C'$ be two smooth projective curves such that 
    each of their irreducible components is geometrically irreducible.
    If $\phi\colon \Pic_{C/\kk} \eto \Pic_{C'/\kk}$ as functors of abelian groups on fields over $\kk$,
    then there exists an isomorphism 
    $\Picf(C) \eto \Picf(C')$ as {group} schemes over $\kk$
    which restricts
    to 
    $\phi\colon \Pic_{C/\kk} \eto \Pic_{C'/\kk}$.
\end{proposition}

We will prove Proposition~\ref{pro-PictoPicf}
based on a Yoneda-type statement for a certain group schemes,
which we now explain.

\begin{lemma}\label{lm:functor_points_birational}
    Let $X, Y$ be irreducible varieties over $\kk$.
    For every isomorphism of the functors of points
    \[ 
    X(-)\xisom{\phi} Y(-) \quad \text{in\ } \Fun(\Field/\kk, \Set),
    \]
    the element $f:=\phi(\delta_X)\in Y(\kk(X))$
    corresponds to a birational isomorphism $X\xdto{f} Y$ over $\kk$,
    where $\delta_X$ is the ``diagonal'' point $\delta_X\in X(\kk(X))$.

    Moreover, for any dominant rational map $\eta : Z \dto X$ 
    which corresponds
    to $\eta \in X(\kk(Z))$, the image
    $\phi(\eta) \in Y(\kk(Z))$ corresponds to 
    $f \circ \eta : Z \dto Y$.
\end{lemma}

Note that for any scheme $X$, 
the functor $X(-)$ is isomorphic to $X'(-)$
where
$X' = \bigsqcup_{x \in X} \Spec(\kk(x))$.
Using this, it is easy to construct examples
of nonisomorphic smooth projective varieties $X$ and $Y$
with isomorphic functors $X(-)$ and $Y(-)$. For example, 
we can take $X = \P^2$ over an algebraically closed field
and $Y = \Bl_p \P^2$.

\begin{proof}
    The rational map $X \xdto{f} Y$
    factors as $X\xdto{f'} Z \subset Y$ where $f'$ is dominant
    and $Z$ is an irreducible subvariety of $Y$.

    We have the following commutative diagram induced by $\kk(Z)\overset{f'}{\subset} \kk(X)$:
    \begin{center}
        \begin{tikzcd}
            X(\kk(Z)) \arrow[r, "\sim"] \arrow[d] & Y(\kk(Z)) \arrow[d] \\
            X(\kk(X))  \arrow[r, "\sim"]  & Y(\kk(X))
        \end{tikzcd}
    \end{center}
    where the lower horizontal arrow sends $\delta_X$ to $f$,
    and the right vertical arrow sends $i\colon Z\subset Y$ to $f$ as well.
    By looking at the element $j\in X(\kk(Z))$ that maps to $i\in Y(\kk(Z))$
    we get that $X\xdto{f'} Z \xdto{j} X$ is the identity, i.e.\ $X$ is birational to $Z$.

    Similarly, $Y$ is birational to a subvariety $W$ of $X$, and since this implies that $\dim X=\dim Y$,
    the subvarieties $Z, W$ must be equal to $Y, X$, respectively. The first claim now follows.

    The second claim follows from the commutativity of the diagram:
    \begin{center}
        \begin{tikzcd}
            X(\kk(X)) \arrow[d] \arrow[r, "\sim"] & Y(\kk(X)) \arrow[d] \\
            X(\kk(Z)) \arrow[r, "\sim"] & Y(\kk(Z))
        \end{tikzcd}\quad
        \begin{tikzcd}
            \delta_{X} \arrow[d, |->] \arrow[r, |->] & f \arrow[d, |->] \\
            \eta \arrow[r, |->] & \phi(\eta)= f \circ \eta 
        \end{tikzcd}
    \end{center}
     where the vertical arrows are induced by the field extension $\kk(X)\subset \kk(Z)$ defined by $\eta$.
\end{proof}

\begin{proposition}\label{pro-YoAb2}
    Let $A_1,A_2$ be abelian varieties over $\kk$. Any 
    isomorphism of functors of abelian groups 
    \[
    A_1(-) \xisom{\phi} A_2(-)\quad \text{in\ } \Fun(\Field/\kk, \Ab)
    \]
    is induced by an isomorphism $A_1 \simeq A_2$ of abelian varieties over $\kk$.
\end{proposition}
\begin{proof}
    By~Lemma~\ref{lm:functor_points_birational} $\phi(\delta_{A_1})$
    corresponds to a birational map $f\colon A_1\dto A_2$,
    however for abelian varieties $f$ extends to an isomorphism of varieties 
    (note that we do not know yet, if $f$ is a group scheme morphism).
    Let $f_*\colon A_1(-)\to A_2(-)$ be the corresponding map of functors of points.
    
    First by Lemma~\ref{lm:functor_points_birational}, 
    $\phi$ agrees with $f_*$ on `dominant' points:
    for an irreducible $\kk$-variety $Y$, if 
    $x\in A_1(\kk(Y))$ corresponds to a dominant morphism $Y \dto A_1$,
    then $\phi(x) = f_*(x)$.

    Second, we check that $f$ is a group scheme homomorphism.
    Let $Y=A_1\times A_1$ and consider the maps $\pr_1, \pr_2, m\colon Y\to A_1$, where $\pr_i$ denotes the canonical projections
    and $m$ denotes the multiplication map. Then $m=\pr_1+\pr_2$ in $A_1(\kk(Y))$ and all these points are `dominant'.
    Therefore 
    \[
    f_*(m)=\phi(m) = \phi(\pr_1)+\phi(\pr_2) = f_*(\pr_1)+f_*(\pr_2),
    \]
    and thus $f\circ m = m\circ (f \circ \pr_1, f \circ \pr_2)$ 
    as maps $A_1\times A_1\to A_2$, which proves the claim.
    
    Finally, let $L\in\Field_\kk$, let $a\in A_1(L)$ and consider $a_{L(A_1)}\in A_1(L(A_1))$.
    By abuse of notation let us write $\delta_{A_1}$ also for the image of the ``diagonal'' point
    in $A_1(L(A_1))$.
    By additivity of $\phi$ we get
    \[
        \phi(\delta_{A_1}+a_{L_{A_1}}) = \phi(\delta_{A_1}) + \phi(a_{L_{A_1}}).
    \]

    The point $\delta_{A_1}+a_{L_{A_1}}$ is `dominant' as it corresponds to the isomorphism $(A_1)_L \xto{+a} (A_1)_L$,
    and hence by the above explanation, $\phi$ agrees with $f_*$ on this point (as well as on $\delta_{A_1})$.
    Therefore 
    \[
        \phi(a_{L_{A_1}})=f_*(\delta_{A_1}+a_{L_{A_1}})- f_*(\delta_{A_1})= f_*(a_{L_{A_1}}),
    \]
    where the last equality uses that $f$ is a group scheme morphism. 
    Since $A_2(L)\to A_2(L(A_1))$ is injective,
    we get that $f_*(a)=\phi(a)$ also in $A_2(L)$.    
\end{proof}

We now deduce a version the last result for the torsors over abelian varieties.
Let $A_i$ be an abelian variety over $\kk$ 
and $T_i$ be a torsor over it, $i=1,2$.
Recall that a morphism $f\colon T_1\to T_2$
induces a unique group scheme morphism $A_1 \to A_2$, which we denote by $f^0$
such that $f$ is induced by it.

\begin{corollary}\label{cor-AbtorsYo}
    For $i=1,2$, let $A_i$ be an abelian variety over $\kk$ 
    and let $T_i$ be a torsor over it.
    Assume that there exist isomorphisms of functors of points
    $\phi\colon A_1(-)\isom A_2(-)$ in  $\Fun(\Field/\kk, \Ab)$
    and $\psi\colon T_1(-)\isom T_2(-)$ in  $\Fun(\Field/\kk, \Set)$
    such that the following diagram commutes:
    \begin{equation}\label{eq:compatible_isom_torsors}
        \begin{tikzcd}
            A_1(-) \times T_1(-) \arrow[r] \arrow[d, "\phi\times \psi"] & T_1(-) \arrow[d, "\psi"] \\
            A_2(-) \times T_2(-) \arrow[r] & T_2(-) 
        \end{tikzcd}
    \end{equation}
    Then there exists a unique isomorphism $f\colon T_1\isom T_2$
    that induces $\psi$ and such that the corresponding isomorphism $f^0\colon A_1\isom A_2$ 
    induces $\phi$.
\end{corollary}
\begin{proof}
    Let $L\in \Field/\kk$ be a field such that $T_1(L)$ (and hence $T_2(L)$ as well) is not empty, let $x\in T_1(L)$.
    Then by~(\ref{eq:compatible_isom_torsors}) the following diagram of isomorphisms of functors $\Field_L\to \Set$
    is commutative:
    \begin{equation}\label{eq:abelian_torsors}
        \begin{tikzcd}
             (A_1)_L(-) \arrow[r, "+x"] \arrow[d, "\phi"]& (T_1)_L(-)\arrow[d, "\psi"]\\
             (A_2)_L(-) \arrow[r, "+\psi(x)"] & (T_2)_L(-)
        \end{tikzcd}
   \end{equation}
    By Lemma~\ref{lm:functor_points_birational} and by the properties of abelian varieties,
    we can define isomorphisms $f^0\colon A_1\isom A_2$  and $f\colon T_1\isom T_2$.
    By Proposition~\ref{pro-YoAb2} $\phi$ is induced by $f^0$.
    
    Note that the composition $(A_1)_L \xto{f^0} (A_2)_L \xto{+\psi(x)} (T_2)_L$
    corresponds to the image of 
    the diagonal point under the lower ``triangle''
    $$(A_1)_L(L(A_1)) \to (A_2)_L(L(A_1)) \to (T_2)_L(L(A_1))$$
    in~\eqref{eq:abelian_torsors}.
    Similarly, the composition $(A_1)_L \xto{+x} (T_1)_L \xto{f} (T_2)_L$
    corresponds to the image of the diagonal point under the composition of the upper ``triangle''
    in~\eqref{eq:abelian_torsors}.
    Therefore we obtain the
    following commutative diagram of isomorphisms of varieties over $L$:
    \begin{equation}\label{eq:abelian_torsorsbis}
        \begin{tikzcd}
            (A_1)_L \arrow[r, "+x"] \arrow[d, "f^0_L"] & (T_1)_L \arrow[d, "f_L"] \\ 
            (A_2)_L \arrow[r, "+\psi(x)"] & (T_2)_L            
        \end{tikzcd}
    \end{equation}       
    Since this is true for all $L$ and $x$, it follows that $\psi$ is induced by $f$,
    and $f^0$ is induced by $f$.
\end{proof}

\begin{corollary}\label{cor-YoAgpsch}
    Let $P_1,P_2$ be abelian group schemes locally of finite type over $\kk$ such that the identity components $P_1^0$, 
    $P_2^0$ are abelian varieties and the quotients
    $P_i/P_i^0$ are constant finitely generated abelian group schemes.
    Every isomorphism 
    $\phi: P_1(-) \eto P_2 (-)$ 
    in $\Fun(\Field/\kk, \Ab)$
    is induced by an isomorphism of $\kk$-group schemes $P_1 \simeq P_2$.
\end{corollary}

\begin{proof}
First note that $\phi$ restricts to an isomorphism
$P_1^0(-) \simeq P_2^0(-)$, as these are
determined as divisible subgroups of $P_i(-)$ over algebraically closed extensions of $\kk$.
By Proposition \ref{pro-YoAb2} we get an isomorphism of abelian varieties $P_1^0 \simeq P_2^0$ which we need to extend to an isomorphism between $P_1$ and $P_2$.

Now consider discrete groups $\pi_0(P_i) = P_i / P_i^0$. For any field extension $L/\kk$ we have an exact sequence
\[
0 \to P_i^0(L) \to P_i(L) \overset{\epsilon_i}\to \pi_0(P_i) 
\]
and the last map is surjective when $L$ is algebraically closed.
In particular
we get an induced isomorphism
$\pi_0(\phi) \colon \pi_0(P_1) \eto \pi_0(P_2)$.

For any $\alpha \in \pi_0(P_i)$ we consider the subfunctor
$\epsilon_i^{-1}(\alpha) \subset P_i(-)$.
We get an isomorphism of functors
$P_1^\alpha(-) \simeq P_2^{\pi_0(\phi)(\alpha)}(-)$,
compatible with the action of $P_1^0(-) \simeq P_2^0(-)$.
Therefore by Corollary~\ref{cor-AbtorsYo},
$\phi$ lifts to an isomorphism of $\kk$-schemes
$P_1^\alpha \simeq P_2^{\pi_0(\phi)(\alpha)}$.
Putting these isomorphisms together we obtain an isomorphism
\[
P_1 \simeq \bigsqcup_{\alpha \in \pi_0(P_1)} P_1^\alpha \simeq
\bigsqcup_{\alpha \in \pi_0(P_1)} P_2^{\pi_0(\phi)(\alpha)} \simeq P_2
\]
that induces $\phi$. Since $\phi$ was an isomorphism of group functors, this isomorphism is an isomorphism of group schemes.
\end{proof}

\begin{proof}[Proof of Proposition~\ref{pro-PictoPicf}]

The isomorphism $\phi: \Pic_{C/\kk} \simeq \Pic_{C'/\kk}$
gives rise to an isomorphism of the functors
$$L/\kk \mapsto \Pic(C_{L^\sep})^{\Gal(L^\sep/L)} 
\quad \text{ and } \quad 
L/\kk \mapsto \Pic(C'_{L^\sep})^{\Gal(L^\sep/L)}$$
from $\Field/\kk$ to $\Ab$.
They are the restrictions of the Picard functors
$\Picf(C)$ and $\Picf(C')$
to $\Field/\kk$.

    Since each irreducible component of $C$ is geometrically integral, the identity component of $\Picf(C)$ 
    is an abelian variety~\cite[Proposition 9.5.19]{Kleiman2005}, and that $\Picf(C)/\Picf[0](C)$ is a constant free finitely generated group scheme. 
    The same statements hold for $C'$ as well. Thus, we can apply Corollary~\ref{cor-YoAgpsch} and obtain
    an isomorphism $\Picf(C)\isom \Picf(C')$ of $\kk$-group schemes.
\end{proof}

\bibliography{__bibliography}
\bibliographystyle{alpha}

\end{document}